\documentclass[11pt,reqno]{amsart}
\usepackage{graphicx}
\usepackage{color}
\usepackage{amsmath,amssymb,amsthm,amsfonts}
\usepackage{hyperref}
\usepackage{mathdots}
\usepackage[foot]{amsaddr}
\usepackage{cases}
\usepackage[numbers,sort&compress]{natbib}
\usepackage{multicol}
\usepackage{enumerate}
\usepackage{enumitem}
\usepackage{tikz}
\usepackage{tikz-3dplot}
\usetikzlibrary{calc}
\usepackage{caption}

\hypersetup{CJKbookmarks=true}

\hypersetup{hidelinks}
\numberwithin{equation}{section}

\def\e{\mathrm{e}}
\def\d{\mathrm{d}}
\def\dt{\frac{\d}{\d t}}
\def\R{\mathbb{R}^2}
\def\Rp{\mathbb{R}^2_{+}}
\def\Div{\operatorname{div}}
\def\Curl{\operatorname{curl}}
\newcommand{\norm}[1]{\left\|#1\right\|}

\newtheorem{thm}{Theorem }[section]

\newtheorem{lemma}[thm]{Lemma }
\newtheorem{theorem}[thm]{Theorem }

\theoremstyle{definition}

\newtheorem{remark}{Remark }[section]

\begin{document}
	\title[]{Global stability of planar rarefaction waves for a hyperbolic-elliptic coupled system under large perturbation}
	\author{Minyi Zhang$^{1}$, Changjiang Zhu$^{2,*}$, Qiaolong Zhu$^{3}$}
    \thanks{*Corresponding author.}
    \address{$^1$Department of Applied Mathematics, Hong Kong Polytechnic University, Hong Kong, China.}
	\address{$^{2,3}$School of Mathematics, South China University of Technology, Guangzhou, China.}
    \email{$^1$minyi.zhang@polyu.edu.hk}
	\email{$^2$machjzhu@scut.edu.cn}
	\email{$^3$mazhuqiaolong@mail.scut.edu.cn}

\begin{abstract}
We study the global stability of planar rarefaction waves for Cauchy problems and initial-boundary value problems for a two-dimensional hyperbolic-elliptic coupled system. If the initial directional derivative is nonnegative, we prove that the solution converges to a planar rarefaction wave as time tends to infinity, even for large wave strength and large initial perturbation. The key is that nonnegativity of this derivative controls the growth of the nonlinear terms. Under this additional monotonicity assumption, we extend the result of Zhang and Zhu (J. Eur. Math. Soc., 2025) from small wave strength and perturbation to large ones. We also extend the one-dimensional result of Hong, Zhang and Zhu (Adv. Math., 2026) to higher dimensions. To our knowledge, this is the first multidimensional result on global stability of nonlinear waves in fluid systems with a hyperbolic structure to allow both large wave strength and large initial perturbation.

\vspace{6mm}
\vspace{3mm}

\end{abstract}
\maketitle
\setcounter{tocdepth}{2}
\tableofcontents

\section{Introduction}

We consider the two-dimensional hyperbolic-elliptic coupled system
\begin{equation}\label{model}
    \begin{cases}
    u_t+f(u)_x+g(u)_y+\Div q=0,\\
    -\nabla\Div q+q+\nabla u=0,
\end{cases}
\end{equation}
where $u=u(x,y,t)$ is an unknown scalar function and $q=(q_1(x,y,t),q_2(x,y,t))$ is an unknown vector-valued function. The nonlinear fluxes are given by $f(u)=\frac{1}{2} au^2$ and $g(u)=\frac{1}{2}b u^2$, where $a>0,b\in\mathbb{R}$ are given constants.

The stability of nonlinear waves, including elementary waves such as shock waves and rarefaction waves, is a central problem in fluid dynamics. Early mathematical studies focused mainly on the local stability of nonlinear waves \cite{huang2010sta,liu1986shock,matsumura2001lar,xin1989asymptotic,huang2006sta,liu1997point,matsumura2001in,matsumura1999con}, that is, stability under small initial perturbation. More recently, considerable attention has turned to global stability under large initial perturbation. Global stability of nonlinear waves has been established for several models with strong dissipation, including viscous conservation laws \cite{hattori1991a,liu1998behaviors,nishihara2002con,nishikawa2000asy} and parabolic-elliptic coupled systems \cite{zhang2024unc,zhu2025unc,zhu2026unc}.

The hyperbolic-elliptic coupled system \eqref{model} is a simplified model for a radiating fluid in the absence of viscosity and heat conduction. It can be viewed as a third-order approximation to the classical Euler equations that accounts for thermal radiation transport. For the physical and mathematical derivation, see \cite{gao2008asymptotic,hamer1971nonlinear,kawashima2004sta}. The interplay between wave propagation in the hyperbolic equation and weak nonlocal dissipation induced by the elliptic coupling makes the stability of nonlinear waves in this system a particularly important problem.

An extensive literature addresses the local stability of hyperbolic-elliptic coupled systems for small wave strength or small initial perturbation. For the one-dimensional Cauchy problem, Kawashima and Nishibata \cite{kawashima1999cauchy,kawashima1999shock} studied the stability of traveling waves and shock waves, and Kawashima and Tanaka \cite{kawashima2004sta} studied the stability of rarefaction waves. For the multidimensional Cauchy problem, the stability of various planar waves was established in \cite{duan2010energy,gao2008asymptotic,gao2008decay,nguyen2012multi,ruan2010asy}. For one-dimensional initial-boundary value problems, stability results have been established stationary solutions, rarefaction waves, composite waves consisting of a stationary solution and a rarefaction wave, and viscous shock waves \cite{ji2022asy,ruan2008asy,zhang2023asy}. Multidimensional initial-boundary value problems have also been studied extensively. See, for instance, \cite{ji2025con,zhang2025asy,zhang2023con}.

However, here remain relatively few results on the global stability of nonlinear waves for hyperbolic-elliptic coupled systems. In a recent breakthrough in one dimension, Hong, Zhang and Zhu \cite{hong2026nonlinear} proved the global stability of rarefaction waves under the assumption that the initial data are nondecreasing. Both the initial perturbation and the wave strength may be arbitrarily large. To our knowledge, this was the first result on the global stability of nonlinear waves under large perturbation for a fluid dynamical system with a hyperbolic structure that imposed no smallness conditions. A natural question arises: Do planar rarefaction waves for multidimensional hyperbolic-elliptic coupled systems remain globally stable when both the wave strength and the initial perturbation are large? We give an affirmative answer to this question. Specifically, we consider the Cauchy problem in the whole space $\R$ and two initial-boundary value problems in the half-space $\Rp$. We prove that if the initial data satisfy a directional monotonicity condition, then solutions exist globally and converge to planar rarefaction waves as time tends to infinity, with no smallness assumption on either the initial perturbation or the wave strength. This extends the results of Gao and Zhu \cite{gao2008asymptotic} for the Cauchy problem and of Zhang and Zhu \cite{zhang2025asy} for the initial-boundary value problem from small perturbation and small wave strength to large perturbation and large wave strength. It also extends the one-dimensional result of Hong, Zhang, and Zhu \cite{hong2026nonlinear} to higher dimensions.

We now formulate the problems under consideration. For the Cauchy problem in the whole space $\R$, we prescribe the initial data
\begin{equation}\label{initial_data}
    u(x,y,0)=u_0(x,y)\to u_\pm, \quad x\to\pm\infty,
\end{equation}
where $u_-<u_+$.

For the initial-boundary value problems in the half-space $\Rp$, we consider two types of boundary conditions. The initial and boundary conditions of the first type are
\begin{equation}
    \label{ib_data1}
    \begin{cases}
        u(x,y,0)=u_0(x,y)\begin{cases}
            =u_-,\quad x=0,\\
            \to u_+,\quad x\to+\infty,
        \end{cases}\\
        u(0,y,t)=u_-,\quad aq_1(0,y,t)+bq_2(0,y,t)=0,
    \end{cases}
\end{equation}
where $0<u_-<u_+$. To specify the compatibility conditions, we define
\begin{equation*}
    \begin{cases}
        U_0(x,y)=u_0,\\
        U_1(x,y)=U_0DU_{0}+U_0-AU_0,\\
        U_2(x,y)=U_1DU_0+U_0DU_1+U_1-AU_1,
    \end{cases}
\end{equation*}
where $D=a\partial_x+b\partial_y$ and the solution operator $A$ is defined in Lemma \ref{lemma_elliptic_problem}.
At $x=0$, the initial data must satisfy the compatibility conditions
\begin{equation}\label{com1}
    U_0(0,y)=u_-, \quad U_1(0,y)=0, \quad U_2(0,y)=0.
\end{equation}

The initial and boundary conditions of the second type are
\begin{equation}
    \label{ib_data2}
    \begin{cases}
        u(x,y,0)=u_0(x,y)\begin{cases}
            =u_-,\quad x=0,\\
            \to u_+,\quad x\to+\infty,
        \end{cases}\\
        u(0,y,t)=u_-,\quad \Div q(0,y,t)=0,
    \end{cases}
\end{equation}
where $0\le u_-<u_+$. To specify the compatibility conditions, we define
\begin{equation*}
    \begin{cases}
        V_0(x,y)=u_0,\\
        V_1(x,y)=V_0DV_{0}+V_0-\e^{-x}u_--\tilde{A}V_0,\\
        V_2(x,y)=V_1DV_0+V_0DV_1+V_1-\tilde{A}V_1,
    \end{cases}
\end{equation*}
where the operator $\tilde{A}$ is defined in \eqref{divq_formulation}. At $x=0$, the initial data must satisfy the compatibility conditions
\begin{equation}\label{com2}
    V_0(0,y)=u_-, \quad V_1(0,y)=0, \quad V_2(0,y)=0.
\end{equation}

\begin{remark}
    In particular, when $u_-=0$, the characteristic velocity of the hyperbolic equation $\eqref{model}_1$ is initially tangential to the boundary, so it is unclear whether a boundary condition is needed. The structure of the system, however, implies that once we impose the boundary condition $\Div q(0,y,t)=0$, we can also prescribe $u(0,y,t)=u_-$ without affecting well-posedness. To see that $u(0,y,t)=u_-=0$, we evaluate $\eqref{model}_1$ at the boundary and use the boundary condition $\Div q(0,y,t)=0$ to obtain
    \begin{equation}\label{1temp1}
        u_t(0,y,t)+u(0,y,t)\left(au_x(0,y,t)+bu_y(0,y,t)\right)=0.
    \end{equation}
    It follows from \eqref{1temp1} that
    \begin{equation*}
        \begin{aligned}
            u(0,y,t)&=u(0,y,0)\exp{\left(-\int_{0}^{t}\left(au_x(0,y,\tau)+bu_y(0,y,\tau)\right)\d\tau\right)}\\
            &=u_0(0,y)\exp{\left(-\int_{0}^{t}\left(au_x(0,y,\tau)+bu_y(0,y,\tau)\right)\d\tau\right)}=0,
        \end{aligned}
    \end{equation*}
    where we have used $u_0(0,y)=0$.
\end{remark}

The planar rarefaction wave is defined by the following Riemann problem
\begin{equation}\label{rarefaction_wave_equation}
    \begin{cases}
        r_t+f(r)_{x}=0,\\
        r(x,0)=r_0(x)=
        \begin{cases}
            u_-,&x<0,\\
            u_+,&x>0.
        \end{cases}
    \end{cases}
\end{equation}
For $t>0$, the solution of \eqref{rarefaction_wave_equation} is given by
\begin{equation}\label{rarefaction_wave}
    r(x,t)=
    \begin{cases}
        u_-,&x\le f'(u_-)t,\\
        (f')^{-1}(x/t),&f'(u_-)t<x<f'(u_+)t,\\
        u_+,&x\ge f'(u_+)t.
    \end{cases}
\end{equation}

We now state our main results on the global stability of planar rarefaction waves.
\begin{theorem}
    \label{main_theorem1}
    Suppose that the left and right far-field states satisfy $u_-<u_+$. Assume that $u_0-\bar{u}_0\in H^3(\R)$ and that for any $(x,y)\in \R$, $au_{0x}+bu_{0y}\ge 0$. Then the Cauchy problem \eqref{model}, \eqref{initial_data} admits a unique solution $(u,q)(x,y,t)$ satisfying
    \begin{equation*}\label{regularity1}
        u-\bar{u}\in C\left([0,+\infty);H^3(\R)\right),\quad q-(\bar{q},0)\in C\left([0,+\infty);H^4(\R)\right).
    \end{equation*}
    Here ${\bar{u}_0}$, ${\bar{u}}$ and $\bar{q}$ are defined in \eqref{smooth_approximation1}. Moreover, for all $(x,y)\in\R$ and $t\ge0$, we have
    \begin{equation}\label{boundedness}
        \inf_{(x,y)\in\R}u_0\le u\le \sup_{(x,y)\in\R}u_0,\quad 0\le au_x+bu_y\le C,\quad \norm{\nabla u}_{L^\infty}\le C,
    \end{equation}
    where $C$ is a positive constant. The solution also has the following asymptotic behavior
    \begin{equation*}
        \lim_{t\to\infty}\sup_{(x,y)\in \R}\left(|u(x,y,t)-r(x,t)|+|q(x,y,t)|\right)=0.
    \end{equation*}
\end{theorem}

\begin{theorem}
    \label{main_theorem2}
    Suppose that the left and right far-field states satisfy $0<u_-<u_+$. Assume that the initial data satisfy the compatibility conditions \eqref{com1}, that $u_0-\bar{u}_0\in H^3\left(\Rp\right)$ and that for any $(x,y)\in \Rp$, $au_{0x}+bu_{0y}\ge 0$. Then the initial-boundary value problem \eqref{model}, \eqref{ib_data1} admits a unique solution $(u,q)(x,y,t)$ satisfying
    \begin{equation*}\label{regularity2}
        u-\bar{u}\in C\left([0,+\infty);H^3\left(\Rp\right)\right), \quad q-(\bar{q},0)\in C\left([0,+\infty);H^4\left(\Rp\right)\right).
    \end{equation*}
    Here ${\bar{u}_0}$, ${\bar{u}}$ and $\bar{q}$ are defined in \eqref{smooth_approximation2}, \eqref{smooth_ib_condition1}. Moreover, for all $(x,y)\in\Rp$ and $t\ge0$, we have
    \begin{equation}\label{boundedness2}
        \inf_{(x,y)\in\Rp}u_0\le u\le \sup_{(x,y)\in\Rp}u_0,\quad 0\le au_x+bu_y\le C,\quad \norm{\nabla u}_{L^\infty}\le C,
    \end{equation}
    where $C$ is a positive constant. The solution also has the following asymptotic behavior
    \begin{equation*}
        \lim_{t\to\infty}\sup_{(x,y)\in \Rp}\left(|u(x,y,t)-r(x,t)|+|q(x,y,t)|\right)=0.
    \end{equation*}
\end{theorem}

\begin{theorem}
    \label{main_theorem3}
    Suppose that the left and right far-field states satisfy $0\le u_-<u_+$. Assume that the initial data satisfy the compatibility conditions \eqref{com2}, that $u_0-\bar{u}_0\in H^3\left(\Rp\right)$ and that for any $(x,y)\in \Rp$, $au_{0x}+bu_{0y}\ge 0$. Then the initial-boundary value problem \eqref{model}, \eqref{ib_data2} admits a unique solution $(u,q)(x,y,t)$ satisfying
    \begin{equation*}\label{regularity3}
        u-\bar{u}\in C\left([0,+\infty);H^3\left(\Rp\right)\right), \quad q-(\bar{q},0)\in C\left([0,+\infty);H^4\left(\Rp\right)\right).
    \end{equation*}
    Here ${\bar{u}_0}$, ${\bar{u}}$ and $\bar{q}$ are defined in \eqref{smooth_approximation2}, \eqref{smooth_ib_condition2}. Moreover, for all $(x,y)\in\Rp$ and $t\ge0$, we have
    \begin{equation}\label{boundedness3}
        \inf_{(x,y)\in\Rp}u_0\le u\le \sup_{(x,y)\in\Rp}u_0,\quad 0\le au_x+bu_y\le C,\quad \norm{\nabla u}_{L^\infty}\le C,
    \end{equation}
    where $C$ is a positive constant. The solution also has the following asymptotic behavior
    \begin{equation*}
        \lim_{t\to\infty}\sup_{(x,y)\in \Rp}\left(|u(x,y,t)-r(x,t)|+|q(x,y,t)|\right)=0.
    \end{equation*}
\end{theorem}
\begin{remark}
    To our knowledge, Theorems \ref{main_theorem1}--\ref{main_theorem3} give the first multidimensional results on the global stability of nonlinear waves for fluid dynamical systems with a hyperbolic structure that allow arbitrarily large wave strength and perturbation within the class of directionally monotone initial data. We remove the smallness assumption on the initial perturbation in Zhang and Zhu \cite{zhang2025asy} and add the monotonicity condition $au_{0x}+bu_{0y}\ge0$. Extending the one-dimensional result of Hong, Zhang, and Zhu \cite{hong2026nonlinear} to two dimensions requires us to overcome several additional difficulties.
\end{remark}
\begin{remark}\label{general}
    Consider general smooth nonlinear fluxes $f$ and $g$ satisfying
    \begin{equation}\label{flux_condition}
        f(0)=f'(0)=g(0)=g'(0)=0,\quad f''(u)\ge a, \quad \forall u\in\mathbb{R}.
    \end{equation}
    Our results rely on property (2) of Lemma \ref{boundedness_monotonicity}, which states that if the directional derivative $au_{0x}+bu_{0y}$ of the initial data is nonnegative, then the corresponding directional derivative $au_{x}+bu_{y}$ of the solution remains nonnegative. The main tool in the proof is the maximum principle. For general nonlinear fluxes, we can introduce the weighted directional derivative $V=f''(u)u_x+g''(u)u_y$, which generalizes the derivative in a fixed direction. Moreover, the nonnegativity condition on the initial weighted directional derivative $V(x,y,0)\ge 0$ coincides with the condition in the criterion of Dafermos \cite[Theorem 6.1.1]{dafermos2016hyperbolic} for the global existence of classical solutions to the corresponding the scalar conservation law. Setting $P=f''(u)q_1+g''(u)q_2$, we find that $V$ satisfies
    \begin{equation}
        \label{temp1_1}
        V_t + f'(u) V_x + g'(u) V_y + V^2 + V + P + \Div q  \left(f'''(u) u_x + g'''(u) u_y\right) = 0.
    \end{equation}
    The difficulty in applying the maximum principle to \eqref{temp1_1} lies in the last term. The sign of $\Div q  \left(f'''(u) u_x + g'''(u) u_y\right)$ is undetermined, so the maximum principle does not apply. The simplest way to eliminate this term is to require $f'''(u)=g'''(u)\equiv 0$. Under \eqref{flux_condition}, we may then take $f(u)=\frac{1}{2} au^2$ and $g(u)=\frac{1}{2}b u^2$ without loss of generality. We therefore restrict our attention to these particular fluxes.
\end{remark}

We next describe the main difficulties and the ideas behind the proof. First, since the wave strength and the initial perturbation may both be arbitrarily large, we cannot use the smallness assumptions of \cite{gao2008asymptotic,zhang2025asy} to control the nonlinear terms in the energy estimates. In one dimension, Hong, Zhang, and Zhu \cite{hong2026nonlinear} used the maximum principle to show that the solution inherits the monotonicity of the initial data, that is, $u_{0x}\ge 0$ implies $u_x\ge 0$. This monotonicity controls the growth of the nonlinear terms and allows the energy estimates to close. Motivated by their argument, we first tried to extend this approach to two dimensions by assuming $u_{0x}\ge 0$, proving $u_x\ge 0$ and then using this property in the energy estimates.

Even if we could prove $u_x\ge 0$, however, the nonlinear tangential flux would still pose a new difficulty in the energy estimates. For instance, consider the Cauchy problem in the whole space. Let $(\bar u,\bar q)(x,t)$ be the smooth one-dimensional approximate solution given by \eqref{smooth_approximation1} and set $v=u-\bar u$ and $p=q-(\bar q,0)$. We differentiate the perturbation system \eqref{reformulated_problem1} with respect to $y$ and pair the two resulting equations with $v_y$ and $p_y$, respectively, in $L^2$. Adding the resulting identities and integrating by parts, we obtain
\begin{equation}\label{temp1_2}
    \frac{1}{2}\dt\norm{v_y}^2+\norm{p_y}^2+\norm{\Div p_y}^2
    +\frac{a}{2}\int_{\R}u_xv_y^2\,\d x\,\d y
    =-\frac{b}{2}\int_{\R}v_y^3\,\d x\,\d y.
\end{equation}
If $u_x\ge 0$, the last term on the left-hand side of \eqref{temp1_2} is nonnegative. When $b\ne 0$, however, the cubic term on the right-hand side arising from the transverse flux $g(u)=bu^2/2$ has no definite sign. For large perturbation, we cannot rely on the smallness of $\norm{v_y}_{L^\infty}$ to absorb this term. Since $\bar u$ is independent of $y$, we have $v_y=u_y$. Moving the cubic term on the right-hand side of \eqref{temp1_2} to the left, we see that the two nonlinear terms combine to give precisely
\begin{equation*}
    \frac{a}{2}\int_{\R}u_xv_y^2\,\d x\,\d y
    +\frac{b}{2}\int_{\R}v_y^3\,\d x\,\d y
    =\frac{1}{2}\int_{\R}(au_x+bu_y)v_y^2\,\d x\,\d y.
\end{equation*}
Thus, proving $au_x+bu_y\ge 0$ would allow us to close the energy estimates. This observation leads us to investigate monotonicity of the solution in this direction. We assume that the initial directional derivative satisfies $au_{0x}+bu_{0y}\ge 0$ and use the maximum principle to show that the directional derivative of the solution remains nonnegative.

Second, for the initial-boundary value problems in the half-space, proving nonnegativity of the directional derivative poses an additional difficulty. The one-dimensional maximum principle argument does not extend directly to two dimensions. To apply the maximum principle to \eqref{temp2_3}, we need to determine the sign of $D\Div q$. For the one-dimensional case in \cite{hong2026nonlinear}, they can express this similar term as a convolution and use the positivity of the kernel to determine the sign. In two dimensions, the anisotropy of the kernel in $x$ and $y$ precludes this approach. We apply the elliptic maximum principle to a shifted version of $aq_1+bq_2$. At a hypothetical first contact point, this gives the sign of $D \Div q$ needed for the contradiction.

Third, the tangential and normal derivatives are coupled in multidimensional energy estimates. Repeated differentiation with respect to $x$ or $y$ destroys the structure of the system and makes it difficult to close the estimates. We find that applying the directional derivative $D=a\partial_x+b\partial_y$ preserves the good structure, allowing us to use the monotonicity of the solution to control the growth of the nonlinear terms and close the estimates. Once we have energy estimates for the directional derivatives, we derive estimates for the tangential derivatives. Combining these two estimates yields the full higher-order energy estimates.

Finally, the initial-boundary value problems require careful treatment of boundary terms. When $u_->0$, we find that for both types of boundary conditions, boundary terms involving higher-order derivatives can be controlled by those involving lower-order derivatives, as shown in Lemmas \ref{boundary_estimate} and \ref{boundary_estimate2}. The lower-order energies thus control the boundary terms arising in the higher-order estimates, and the energy argument proceeds much as in the Cauchy problem. When $u_-=0$, this control breaks down for the second type of boundary conditions. In this case, the boundary equations simplify because $u_-=0$. Energy estimates for these equations then yield bounds on the space-time integrals of the boundary terms, as shown in Lemma \ref{3lemma_boundary}.

The rest of the paper is organized as follows. Section 2 collects some preliminary results, including properties of the Bessel potential, a Green's function representation for the elliptic problem \eqref{elliptic_problem} in the half-space, and estimates for its solution operator. In Section 3, we consider the Cauchy problem in the whole space and prove Theorem \ref{main_theorem1}. In Section 4, we study the initial-boundary value problems in the half-space and derive {\it a priori} estimates for the first and second types of boundary conditions, completing the proofs of Theorems \ref{main_theorem2} and \ref{main_theorem3}, respectively.

\section{Preliminaries}
We first introduce the notation used throughout the paper. The letter $C$ denotes a generic positive constant. For a nonnegative integer $m$, we write the Sobolev space $H^m\left(\R\right)$ or $H^m\left(\Rp\right)$ as $H^m$ when there is no risk of confusion, and denote its norm by $\norm{\cdot}_{H^m}$. For $m=0$, we have $H^0=L^2$, with norm $\norm{\cdot}_{L^2}$, abbreviated to $\norm{\cdot}$. For $1\le p\le +\infty$, we write $\norm{f(\cdot,t)}_{L^p}$ as $\norm{f(t)}_{L^p}$ or $\norm{f}_{L^p}$. We define the curl by $\Curl (f_1,f_2)=\partial_x f_2-\partial_y f_1$ and the directional derivative by $Df(x,y)=(a\partial_x+b\partial_y)f$.

We recall some properties of the Bessel potential from \cite{duan2010energy,ito1997bv,kawashima1999cauchy}. For any $(x,y)\in\R$, let
\begin{equation}\label{bessel_potential}
	K(x,y)=\frac{1}{4\pi}\int_{0}^{\infty}s^{-1}\e^{-s-\frac{x^2+y^2}{4s}}\d s
\end{equation}
denote the Bessel potential. It satisfies
\begin{equation}\label{bessel_properties}
	K(x,y)>0,\quad\int_{\R}K(x,y)\d x\d y=1,\quad \norm{\nabla K}_{L^1}\le C,\quad \Delta K*g=-g+K*g.
\end{equation}
The solution of the Helmholtz equation
\begin{equation*}
	-\Delta w+w=g,\quad (x,y)\in\R
\end{equation*}
can then be represented as
\begin{equation*}\label{convolution}
	w(x,y)=K*g(x,y).
\end{equation*}

Let $\beta=\frac{b}{a}$ and consider the following elliptic problem in the half-space
\begin{equation}\label{elliptic_problem}
    \begin{cases}
        -\Delta w+w=g,\quad(x,y)\in\Rp, \\
        w_x(0,y)+\beta w_y(0,y)=0,\quad y\in\mathbb{R}.
    \end{cases}
\end{equation}
\begin{lemma}\label{lemma_elliptic_problem}
    Denote the solution operator for the elliptic problem \eqref{elliptic_problem} by $A$. There exists an integral kernel $G(x,x',y)$ such that the solution is given by
    \begin{equation}
        \label{elliptic_solution}
        w(x,y)=Ag=\int_{\Rp}G(x,x',y-y')g(x',y')\d x' \d y'.
    \end{equation}
    The kernel $G$ satisfies
    \begin{equation}
        \label{kernel_properties}
        G(x,x',y)\ge0,\quad \int_{\Rp}G(x,x',y-y')\d x'\d y'=1.
    \end{equation}
    The solution $w=Ag$ satisfies
    \begin{equation}
        \label{elliptic_solution_properties}
        \norm{Ag}_{L^\infty}\le \norm{g}_{L^\infty}, \quad \norm{\nabla Ag}_{L^\infty}\le C_0 \norm{g}_{L^\infty}.
    \end{equation}
\end{lemma}
\begin{proof}
    Taking the Fourier transform of $\eqref{elliptic_problem}$ with respect to $y$, denoting the frequency by $k$ and setting $\lambda=\sqrt{1+k^2}$, we obtain the following boundary value problem for a second-order ordinary differential equation
    \begin{equation}
        \label{2_ode}
        \begin{cases}
            -\hat{w}_{xx}+\lambda^2\hat{w}=\hat{g}, \quad (x,k)\in\Rp,\\
            \hat{w}_x(0,k)+i\beta k\hat{w}(0,k)=0,\quad k\in\mathbb{R}.
        \end{cases}
    \end{equation}
    Solving \eqref{2_ode} by the method of images gives the Green's function
    \begin{equation}\label{Green_kernel}
        \begin{aligned}
            [b]
            \hat{G}(x,x',k)=&\frac1{2\lambda}
            \left(\e^{-\lambda|x-x'|}+\frac{\lambda+i\beta k}{\lambda-i\beta k}\e^{-\lambda(x+x')}\right)\\
            =&\frac1{2\lambda}\e^{-\lambda|x-x'|}-\frac1{2\lambda}\e^{-\lambda(x+x')}+\frac{1}{\lambda-i\beta k}\e^{-\lambda(x+x')}\\
            =&\frac1{2\lambda}\e^{-\lambda|x-x'|}-\frac{1}{2\lambda}\e^{-\lambda(x+x')}+\int_{0}^{+\infty}\e^{-\lambda(x+x'+r)}\e^{i\beta kr}\d r.
        \end{aligned}
    \end{equation}
    In the last step we used $\lambda-i\beta k\neq0$ and the Laplace integral formula. For any $s> 0$, we define the one-dimensional kernel
    \begin{equation}
        \label{Ps}
        P_s(y)=\frac{s}{2\sqrt\pi}\int_0^\infty
        \tau^{-\frac{3}{2}}\e^{-\frac{s^2}{4\tau}}\e^{-\tau}
        H_\tau(y)\d\tau\ge 0,
    \end{equation}
    where $H_\tau$ is the heat kernel
    \begin{equation*}
        H_\tau(y)=\frac1{\sqrt{4\pi\tau}}\e^{-\frac{y^2}{4\tau}}.
    \end{equation*}
    For $s=0$, we define the kernel by its distributional limit, the Dirac delta distribution, so that $P_0=\delta_0$. Taking the Fourier transform of $P_s(y)$ gives
    \begin{equation}
        \label{Ps_hat}
        \begin{aligned}
            [b]
            \hat{P}_s(k)=\frac{s}{2\sqrt\pi}\int_0^\infty
            \tau^{-\frac{3}{2}}\e^{-\frac{s^2}{4\tau}}\e^{-\tau(1+k^2)}\d\tau=\e^{-s(\sqrt{1+k^2})}=\e^{-s\lambda}.
        \end{aligned}
    \end{equation}
    Combining \eqref{Green_kernel}, \eqref{Ps} and \eqref{Ps_hat} and taking the inverse Fourier transform, we obtain
    \begin{equation}
        \label{G_kernel}
        G(x,x',y)=K(x-x',y)-K(x+x',y)+\int_{0}^{+\infty}P_{x+x'+r}(y+\beta r)\d r\ge 0.
    \end{equation}
    Thus there exists an integral kernel $G(x,x',y)$ such that the solution of \eqref{elliptic_problem} is given by \eqref{elliptic_solution}. A further calculation using \eqref{Green_kernel} yields
    \begin{equation*}
        \begin{aligned}
            \int_{\Rp}G(x,x',y-y')\d x'\d y'=&\int_{\Rp}G(x,x',z)\d x'\d z=\int_{0}^{+\infty}\hat{G}(x,x',0)\d x'\\
            =&\int_{0}^{+\infty}\left(\frac{1}{2}\e^{-|x-x'|}-\frac{1}{2}\e^{-(x+x')}+\int_{0}^{+\infty}\e^{-(x+x'+r)}\d r\right)\d x'=1.
        \end{aligned}
    \end{equation*}
    It follows from \eqref{kernel_properties} that
    \begin{equation*}
        \norm{Ag}_{L^\infty}\le \norm{G}_{L^1}\norm{g}_{L^\infty}\le \norm{g}_{L^\infty}.
    \end{equation*}
    We next estimate $\nabla Ag$ as follows
    \begin{equation}
        \label{temp2_0002}
        \begin{aligned}
            [b]
            \norm{\nabla Ag}_{L^\infty}\le &\norm{g}_{L^\infty}\sup_{(x,y)\in \Rp}\int_{\Rp}\left|\nabla K(x-x',y-y')-\nabla K(x+x',y-y')\right|\d x'\d y'\\
            &+\norm{g}_{L^\infty}\sup_{(x,y)\in \Rp}\int_{\Rp}\int_{0}^{+\infty}|\nabla P_{x+x'+r}(y-y'+\beta r)|\d r\d x'\d y'.
        \end{aligned}
    \end{equation}
    We begin by estimating the last term in \eqref{temp2_0002} as follows
    \begin{equation}
        \label{temp2_0003}
        \begin{aligned}
            [b]
            &\int_{\Rp} \int_{0}^{+\infty}|\nabla P_{x+x'+r}(y-y'+\beta r)|\d r\d x'\d y'\\
            \le&\int_{0}^{+\infty}\int_{x+x'}^{+\infty}\left(\norm{\partial_s P_{s}}_{L^1(\mathbb{R})}+\norm{\partial_y P_{s}}_{L^1(\mathbb{R})}\right)\d s\d x'\\
            =&\int_{x}^{+\infty}(s-x)\left(\norm{\partial_s P_{s}}_{L^1(\mathbb{R})}+\norm{\partial_y P_{s}}_{L^1(\mathbb{R})}\right)\d s\\
            \le &\int_{0}^{+\infty}s\left(\norm{\partial_s P_{s}}_{L^1(\mathbb{R})}+\norm{\partial_y P_{s}}_{L^1(\mathbb{R})}\right)\d s\\
            \le& C\int_{0}^{+\infty}\int_{0}^{+\infty}\e^{-\tau-\frac{s^2}{4\tau}}\left(s^2\tau^{-2}+s\tau^{-\frac{3}{2}}+s^3\tau^{-\frac{5}{2}}\right)\d\tau\d s\\
            \le & C\int_{0}^{+\infty}\e^{-\tau}\tau^{-\frac{1}{2}}\d\tau\le C_0.
        \end{aligned}
    \end{equation}
    Combining \eqref{bessel_properties}, \eqref{temp2_0002} and \eqref{temp2_0003} gives \eqref{elliptic_solution_properties}.
\end{proof}

We use the maximum principle to show that the solution is bounded and that its directional derivative is nonnegative and bounded, as asserted in \eqref{boundedness} of Theorem \ref{main_theorem1}. These bounds are crucial for the energy estimates under large perturbation derived below.

\begin{lemma}\label{boundedness_monotonicity}
    Let $(u,q)$ be a solution of the Cauchy problem \eqref{model}, \eqref{initial_data} or of either of the initial-boundary value problems \eqref{model}, \eqref{ib_data1} and \eqref{model}, \eqref{ib_data2}. Let $\Omega=\R$ or $\Rp$, as appropriate. If the initial data $u_0(x,y)$ are bounded and we set
    $$a^-=\inf_{(x,y)\in\Omega}u_{0}(x,y),\quad a^+=\sup_{(x,y)\in\Omega}u_{0}(x,y),$$
    then the solution has the following properties:
    \begin{enumerate}
        \item For all $(x,y)\in\Omega$ and $t\ge0$, we have
        \begin{equation*}
            a^-\le u(x,y,t)\le a^+.
        \end{equation*}
        \item In addition, if the initial directional derivative satisfies $au_{0x}+bu_{0y}\ge0$, then the corresponding derivative of the solution remains nonnegative. In other words, for all $(x,y)\in\Omega$ and $t\ge0$, we have
        \begin{equation}\label{nonnegative}
            au_x(x,y,t)+bu_y(x,y,t)\ge0.
        \end{equation}
        \item In addition to the hypothesis of (2), if the initial derivatives $u_{0x}$ and $u_{0y}$ are bounded, then the derivatives of the solution are also bounded. More precisely, for all $(x,y)\in\Omega$ and $t\ge0$, we have
        \begin{equation}
            |u_x(x,y,t)|+|u_y(x,y,t)|\le C.
        \end{equation}
    \end{enumerate}
\end{lemma}
\begin{proof}
    The proofs for the initial-boundary value problems \eqref{model}, \eqref{ib_data1} and \eqref{model}, \eqref{ib_data2} differ from that for the Cauchy problem \eqref{model}, \eqref{initial_data} only in the treatment of boundary terms. We therefore give the proof only for the initial-boundary value problems.

    {\bf Proof of property (1) for the first type of boundary conditions. }As in \cite{zhu2026unc,hong2026nonlinear}, we need to reduce the system \eqref{model} to a scalar equation. Since the boundary condition involves $aq_1+bq_2$, we first reformulate the elliptic equation.
    Set
   \begin{equation}
        \label{2-16}
        \phi=\Div q-u,
    \end{equation}
    so that $\eqref{model}_2$ gives $q=\nabla\phi$.
    Combining the definition of $\phi$ with the boundary conditions, we find that $\phi$ solves the elliptic boundary value problem
    \begin{equation}
        \label{boundary_problem}
        \begin{cases}
            -\Delta\phi+\phi+u=0,\quad (x,y)\in\Rp,\;t>0,\\
            \phi_{x}(0,y,t)+\beta \phi_{y}(0,y,t)=0,\quad y\in\mathbb{R}.
        \end{cases}
    \end{equation}
    Lemma \ref{lemma_elliptic_problem} gives
    \begin{equation}
        \label{temp2_0004}
        \phi(x,y,t)=-\int_{\Rp}G(x,x',y-y')u(x',y',t)\d x'\d y'.
    \end{equation}
Combining \eqref{2-16} and \eqref{temp2_0004} with \eqref{model}$_1$, we obtain the single equation
    \begin{equation}
        \label{temp2_2}
        u_t+auu_x+buu_y+u-\int_{\Rp}G(x,x',y-y')u(x',y',t)\d x'\d y'=0.
    \end{equation}
    The properties of the kernel $G$ in \eqref{kernel_properties} and the maximum principle yield the boundedness of the solution. We omit the details, as the argument is the same as in \cite{hong2026nonlinear,zhu2026unc}.

    {\bf Proof of property (2) for the first type of boundary conditions. }Differentiating $\eqref{model}_1$ with the operator $D$ gives
    \begin{equation}
        \label{temp2_3}
        Du_t+(Du)^2+uD^2u+ D\Div q=0.
    \end{equation}
    Set $W=Du+\varepsilon t +\varepsilon$, where $\varepsilon>0$ will be chosen below. Then \eqref{temp2_3} becomes
    \begin{equation}\label{first-order}
        W_t+uDW+\left(W-2\varepsilon(t+1)\right)W+D\Div q=\varepsilon(1-\varepsilon(t+1)^2).
    \end{equation}
    Choosing $0<\varepsilon<\frac{1}{(T+1)^2}$, we obtain for any $0<t\le T$
	\begin{equation}
		\label{temp2_4}
		1-\varepsilon (t+1)^2>1-\frac{(t+1)^2}{(T+1)^2}\ge 0.
	\end{equation}
    We claim that for all $(x,y,t)\in[0,+\infty)\times\mathbb{R}\times[0,T]$ we have $W(x,y,t)>0$, where $T>0$ is arbitrary. First, the initial data satisfy $W(x,y,0)=au_{0x}+bu_{0y}+\varepsilon>0$. We next consider the boundary.
    The initial monotonicity condition $au_{0x}+bu_{0y}\ge 0$, property (1) and the boundary condition $u(0,y,t)=u_-$ imply $u_-=a^-\le u(x,y,t)$. Hence $u_x(0,y,t)\ge 0$.
    It follows that on the boundary
    \begin{equation}\label{temp2_s1}
        \begin{aligned}
            W(0,y,t)=au_x(0,y,t)+bu_y(0,y,t)+\varepsilon t+\varepsilon\ge\varepsilon t+\varepsilon>0.
        \end{aligned}
    \end{equation}

    We now prove positivity in the interior. Suppose that there is a first time
	\begin{equation*}
		t_0=\inf_{0<t\le T}\left\{t\;\big|\; W(x,y,t)=0, \quad \exists\; (x,y)\in\Rp\right\}.
	\end{equation*}
	Then there exists a point $(x_0,y_0)\in\Rp$ such that $W(x_0,y_0,t_0)=0$ and for all $(x,y)\in[0,+\infty)\times\mathbb{R}$ we have $W(x,y,t_0)\ge0$. At this minimum,
    \begin{equation}
        \label{temp2_7}
        \nabla W(x_0,y_0,t_0)=0,\quad W_t(x_0,y_0,t_0)\le 0.
    \end{equation}
    Substituting $W(x_0,y_0,t_0)=0$, \eqref{temp2_4} and \eqref{temp2_7} into \eqref{first-order} gives
    \begin{equation}
        \label{contradiction}
        D\Div q(x_0,y_0,t_0)>0.
    \end{equation}

    We now derive a contradiction. 
    
    Multiplying the first component of $\eqref{model}_2$ by $a$ and the second component of $\eqref{model}_2$ by $b$ and adding the two equations, we obtain the scalar equation
    \begin{equation}
        \label{temp2_8}
        -D\Div q+aq_1+bq_2+Du=0.
    \end{equation}
    At the minimum point, $W(x_0,y_0,t_0)=Du(x_0,y_0,t_0)+\varepsilon t_0+\varepsilon=0$ and \eqref{temp2_8} give
    \begin{equation}
        \label{temp2_9}
            D\Div q(x_0,y_0,t_0)=aq_1(x_0,y_0,t_0)+bq_2(x_0,y_0,t_0)-\varepsilon t_0-\varepsilon.
    \end{equation}
    Set $\varphi(x,y)=aq_1(x,y,t_0)+bq_2(x,y,t_0)-\varepsilon t_0-\varepsilon$. From $q=\nabla \phi$ and \eqref{boundary_problem}, we see that $q$ satisfies
    \begin{equation}
        \label{q_elliptic}
        -\Delta q+q+\nabla u=0.
    \end{equation}
    Multiplying the first component of \eqref{q_elliptic} by $a$ and the second component of \eqref{q_elliptic} by $b$ and adding, we find that $\varphi$ satisfies the elliptic equation
    \begin{equation}
        \label{temp2_10}
        -\Delta \varphi(x,y)+\varphi(x,y)=-W(x,y,t_0),\quad (x,y)\in \Rp.
    \end{equation}
    In view of the decay at infinity, the boundary condition $\varphi(0,y)=-\varepsilon t_0-\varepsilon<0$ and the inequality $-W(x,y,t_0)\le0$, the strong maximum principle for linear elliptic equations gives $\varphi(x,y)\le 0$. Consequently, \eqref{temp2_9} yields $D\Div q(x_0,y_0,t_0)\le 0$, contradicting \eqref{contradiction}. Thus, for all $(x,y,t)\in[0,+\infty)\times\mathbb{R}\times[0,T]$ we have $W(x,y,t)>0$. Letting $\varepsilon\to 0+$, we conclude that $Du(x,y)\ge0$.

    {\bf Proof of property (3) for the first type of boundary conditions. }
    We first prove that $u_x$ is bounded. Differentiating $\eqref{model}_1$ with respect to $x$ and using the first component of $\eqref{model}_2$, we obtain
    \begin{equation}
        \label{temp2_14}
        u_{xt}+u_{x}Du+uDu_x+u_x+q_1=0.
    \end{equation}
    Let $X=u_x-M$, where $M$ is a constant to be determined. Then \eqref{temp2_14} becomes
    \begin{equation}\label{first-orderx}
        X_t+(X+M)Du+uDX+X+M+q_1=0.
    \end{equation}
    We next estimate $q_1$. Lemma \ref{lemma_elliptic_problem}, the identity $q=\nabla \phi$, property (1) and Young's inequality give
    \begin{equation}
        \label{q1}
            |q_1|= |\partial_x \phi|
            \le C_0\norm{u}_{L^\infty}\le C_0a^+.
    \end{equation}
    For all $(x,y)\in[0,+\infty)\times\mathbb{R}$, we may assume that $m^- \le u_{0x}(x,y)\le m^+$. To obtain a lower bound for $u_x$, choose $M=m^--|m^-|-C_0a^+-1<0$. Initially, we have $X(x,y,0)=u_{0x}-m^-+|m^-|+C_0a^++1>0$. At the boundary, arguing as in \eqref{temp2_s1}, we obtain
    \begin{equation*}
        X(0,y,t)=u_{x}(0,y,t)-M>0.
    \end{equation*}


    We now prove by contradiction that for all $(x,y,t)\in\Rp\times(0,+\infty)$ we have $X(x,y,t)>0$. Suppose that there is a first time
	\begin{equation*}
		t_1=\inf_{t>0}\left\{t\;\big|\; X(x,y,t)=0, \quad \exists\; (x,y)\in\Rp\right\},
	\end{equation*}
	so that there exists a point $(x_1,y_1)\in\Rp$ such that $X(x_1,y_1,t_1)=0$. At this minimum,
    \begin{equation}
        \label{temp2_16}
        \nabla X(x_1,y_1,t_1)=0,\quad X_t(x_1,y_1,t_1)\le 0.
    \end{equation}
    By \eqref{q1} and property (2), we have
    \begin{equation}
        \label{temp2_17}
        M+q_1(x_1,y_1,t_1)<0,\quad MDu(x_1,y_1,t_1)\le 0.
    \end{equation}
    Combining $X(x_1,y_1,t_1)=0$, \eqref{temp2_16} and \eqref{temp2_17}, we find that the left-hand side of \eqref{first-orderx} is strictly negative, which is a contradiction. Thus $u_x(x,y,t)>M$. The upper bound for $u_x$ and the bounds for $u_y$ follow by similar arguments, so we omit the details.

    {\bf Proof of property (1) for the second type of boundary conditions. }Using an extension argument as in \cite{zhu2026unc}, we obtain
    \begin{equation}\label{divq_formulation}
        \begin{aligned}[b]
            \Div q(x,y,t)
            =&u(x,y,t)-C_1(x,y) u_-\\
            &-\int_{\Rp}\left(K(x-x',y-y')-K(x+x',y-y')\right)u(x',y',t)\d x'\d y'\\
            \triangleq&u-\e^{-x}u_--\tilde{A}u,
        \end{aligned}
	\end{equation}
    where, for each $(x,y)\in\Rp$,
    \begin{equation}\label{sign_C1}
        \begin{aligned}[b]
            C_1(x,y)&=1-\int_{\Rp}\left(K(x-x',y-y')-K(x+x',y-y')\right)\d x'\d y'\\
            &=1-\int_{0}^{+\infty} \left( \frac{1}{2}\e^{-|x-x'|} - \frac{1}{2}\e^{-(x+x')} \right) dx' \\ &= 1-\frac{1}{2} \int_{0}^{x} \e^{-(x-x')} dx'- \frac{1}{2} \int_{x}^{+\infty} \e^{-(x'-x)} dx' + \frac{1}{2} \int_{0}^{+\infty} \e^{-(x+x')} dx'\\
            &=\e^{-x}.
        \end{aligned}
	\end{equation}
    Substituting \eqref{divq_formulation} into $\eqref{model}_1$ yields a scalar equation. The maximum principle then gives the boundedness of the solution. We omit the remaining details.

    {\bf Proof of property (2) for the second type of boundary conditions. }The proof is similar to that of property (2) for the first type of boundary conditions. The main difference lies in the estimate of the boundary term $\varphi(0,y)$. From $\eqref{model}_2$ and \eqref{divq_formulation}, we obtain $q_2(0,y,t_0)=0$ and
    \begin{equation}
        \label{temp2_0006}
        \begin{aligned}
            [b] q_1(0,y,t_0)=&-\partial_x\int_{\Rp}\left(K(x-x',y-y')-K(x+x',y-y')\right)\\
            &\times\left(u(x',y',t_0)-u_-\right)\d x'\d y'\Big|_{x=0}\\
            \triangleq&\partial_xh(x,y)\Big|_{x=0}.
        \end{aligned}
    \end{equation}
    Property (1) gives $u_-\le u$, which implies
    \begin{equation}
        \label{temp2_0007}
        h(0,y)=0,\quad h(x,y)\le0, \quad \forall x\in\mathbb{R}_+.
    \end{equation}
    Combining \eqref{temp2_0006} and \eqref{temp2_0007} yields
    \begin{equation*}
        \varphi(0,y)=aq_1(0,y,t_0)+bq_2(0,y,t_0)-\varepsilon t_0-\varepsilon=a\partial_xh(0,y)-\varepsilon t_0-\varepsilon< 0.
    \end{equation*}


    {\bf Proof of property (3) for the second type of boundary conditions. }The proof is similar to that of property (3) for the first type of boundary conditions. The main difference lies in the expressions for $q_1$, $q_2$ and $\Div q$. From \eqref{divq_formulation} and $\eqref{model}_2$, we obtain
    \begin{equation}\label{q}
        \begin{aligned}
            [b]
            &q(x,y,t)\\
            =&\begin{pmatrix}\displaystyle u_- {\e}^{-x} -\int_{\mathbb{R}_+^2} \left[ K_x(x-x',\ y-y') - K_x(x+x',\ y-y') \right] u(x',y',t) \, dx'dy' \\
            \displaystyle -\int_{\mathbb{R}_+^2} \left[ K_y(x-x',\ y-y') - K_y(x+x',\ y-y') \right] u(x',y',t) \, dx'dy'
            \end{pmatrix}.
        \end{aligned}
    \end{equation}
   Formula \eqref{q} yields an estimate analogous to \eqref{q1}.
\end{proof}

\section{The Cauchy Problem}
In this section, we study the stability of planar rarefaction waves for the Cauchy problem. Since the problem is multidimensional and the rarefaction wave $r(x,t)$ is only Lipschitz continuous, we need a smooth approximation to the rarefaction wave. Following \cite{gao2008asymptotic,duan2010energy}, we construct an approximation by solving a one-dimensional hyperbolic-elliptic coupled system. Let $(\bar{u},\bar{q})(x,t)$ solve the Cauchy problem
\begin{equation}\label{smooth_approximation1}
    \begin{cases}
        \bar{u}_t+a\bar{u}\bar{u}_x+\bar{q}_x=0, \quad x\in\mathbb{R},\; t>0,\\
        -\bar{q}_{xx}+\bar{q}+\bar{u}_x=0,\quad x\in\mathbb{R},\; t>0,\\
        \bar{u}(x,0)=\bar{u}_0(x),
    \end{cases}
\end{equation}
where, as $x\to\pm \infty$, $\bar{u}_0(x)\to u_{\pm}$. If $\bar{u}_0$ satisfies the assumptions of the following lemma, then the solution of the Cauchy problem \eqref{smooth_approximation1} exists and converges to the rarefaction wave.
\begin{lemma}\label{smooth_approximation_properties1}
    Suppose that $u_-<u_+$, $\bar{u}_0-r_0\in L^2(\mathbb{R})$, $\bar{u}_{0x}\in H^3(\mathbb{R})$ and $\bar{u}_{0x}(x)\ge 0$ for any $x\in \mathbb{R}$. Then the Cauchy problem \eqref{smooth_approximation1} admits a unique solution $(\bar{u},\bar{q})$ satisfying
    \begin{equation*}
        \bar{u}-r\in C\left([0,+\infty);L^2(\mathbb{R})\right), \quad \bar{u}_x\in C\left([0,+\infty);H^3(\mathbb{R})\right),\quad \bar{q}\in C\left([0,+\infty);H^5(\mathbb{R})\right).
    \end{equation*}
    In addition, the solution has the following properties:
    \begin{enumerate}
        \item For all $x\in \mathbb{R}$ and $t\ge0$, we have
        \begin{equation*}
            u_-\le\bar{u}(x,t)\le u_+,\quad \bar{u}_x(x,t)\ge 0.
        \end{equation*}
        \item For all $t\ge0$, we have
        \begin{equation*}
            \norm{\bar{u}_{x}}^2_{H^3}+\norm{\bar{u}_{t}}^2_{H^3}+\int_{0}^{t}\left(\norm{\bar{u}_{xx}}^2_{H^2}+\norm{\bar{u}_{xt}}^2_{H^2}\right)\d\tau\le C.
        \end{equation*}
        \item As $t\to+\infty$, we have
        \begin{equation*}
            \lim_{t\to\infty}\sup_{x\in \mathbb{R}}\left(|\bar{u}(x,t)-r(x,t)|+|\bar{q}(x,t)|\right)=0.
        \end{equation*}
    \end{enumerate}
\end{lemma}
\begin{remark}\label{remark1}
    The proof of this lemma follows closely that in \cite{hong2026nonlinear}, where the initial data are assumed to satisfy $\bar{u}_0-r_0\in L^2(\mathbb{R})$, $\bar{u}_{0x}\in H^1(\mathbb{R})$ and $\bar{u}_{0x}(x)\ge 0$ for any $x\in \mathbb{R}$. We need higher regularity here and therefore require $\bar{u}_{0x}\in H^3(\mathbb{R})$. The higher regularity follows from higher-order energy estimates along the lines of \cite{hong2026nonlinear}. We omit the details of the calculations.
\end{remark}

\subsection{Reformulation of the Problem}
Set
\begin{equation*}
    v=u-\bar{u},\quad p=q-(\bar{q},0).
\end{equation*}
From \eqref{model}, \eqref{initial_data} and \eqref{smooth_approximation1}, we obtain the perturbation problem
\begin{equation}\label{reformulated_problem1}
    \begin{cases}
        v_t + (v+\bar{u})D v + a \bar{u}_x v + \Div p = 0,\quad (x,y)\in\R,\; t>0, \\
        -\nabla \Div p + p + \nabla v = 0,\quad (x,y)\in\R,\; t>0,\\
        v(x,y,0)=v_0(x,y)=u_0(x,y)-\bar{u}_{0}(x), \quad(x,y)\in \R.
    \end{cases}
\end{equation}
We now state the local existence result and the {\it a priori} estimates for solutions of the Cauchy problem \eqref{reformulated_problem1}.
\begin{lemma}
    [Local existence]\label{local_existence1}
    Under the assumptions of Theorem \ref{main_theorem1}, the initial norm $\norm{v_0}_{H^3}$ determines a positive time $T_0$ such that the Cauchy problem \eqref{reformulated_problem1} admits a unique solution $(v,p)$ satisfying
    \begin{equation*}
        v\in C\left([0,T_0];H^3(\R)\right), \quad p\in C\left([0,T_0];H^4(\R)\right).
    \end{equation*}
\end{lemma}
\begin{lemma}
    [A priori estimates]\label{a_priori1}
    Under the assumptions of Theorem \ref{main_theorem1}, let $T>0$ be arbitrary and suppose that $(v,p)$ solves the Cauchy problem \eqref{reformulated_problem1} on $[0,T]$. Then for any $t\in[0,T]$, we have
    \begin{equation*}
        \begin{aligned}
            &\norm{v}^2_{H^3}+\norm{p}^2_{H^4}+\norm{v_t}^2_{H^2}+\norm{p_t}^2_{H^3}+\int_{0}^{t}\left(\norm{\nabla v}^2_{H^2}+\norm{p}^2_{H^4}+\norm{v_t}^2_{H^2}+\norm{p_t}^2_{H^3}\right)\d\tau\le C,
        \end{aligned}
    \end{equation*}
    where $C$ is independent of $t$ and $T$.
\end{lemma}
A continuity argument extends the local solution given by Lemma \ref{local_existence1} to all time by means of the {\it a priori} estimates in Lemma \ref{a_priori1}, thus establishing global existence.

\subsection{A Priori Estimates}
In this subsection, we prove the {\it a priori} estimates in Lemma \ref{a_priori1}. Lemmas \ref{boundedness_monotonicity} and \ref{smooth_approximation_properties1} give the following uniform bounds on the solution and its derivatives, together with the directional monotonicity of the solution
\begin{equation}\label{v_boundedness}
    \norm{v(t)}_{L^\infty}\le \norm{u(t)}_{L^\infty}+\norm{\bar{u}(t)}_{L^\infty}\le C,\quad \forall t\ge 0,
\end{equation}
\begin{equation}
    \label{v_xy_boundedness}
    \norm{\nabla v(t)}_{L^\infty}\le \norm{\nabla u(t)}_{L^\infty}+\norm{\bar{u}_x(t)}_{L^\infty}\le C,\quad \forall t\ge 0,
\end{equation}
\begin{equation}\label{monotonicity}
    Dv(x,y,t)+a\bar{u}_{x}(x,t)=Du(x,y,t)\ge 0,\quad \forall (x,y)\in \R,\; t\ge 0.
\end{equation}
These bounds play a crucial role in the energy estimates below. We begin with the basic energy estimate.
\begin{lemma}\label{lemma_energy1}
    Under the assumptions of Lemma \ref{a_priori1}, let $T>0$ be arbitrary and suppose that $(v,p)$ solves the Cauchy problem \eqref{reformulated_problem1} on $[0,T]$. Then for any $t\in[0,T]$, we have
    \begin{equation}
        \label{1energy1}
        \norm{v}^2 + \int_{0}^{t} \left( \norm{\sqrt{\bar{u}_x}v}^2 +  \norm{\Div p}^2 + \norm{p}^2 \right) d\tau \le C.
    \end{equation}
\end{lemma}
\begin{proof}
    Multiplying $\eqref{reformulated_problem1}_1$ by $v$, taking the inner product of $\eqref{reformulated_problem1}_2$ with $p$ and adding, we obtain
    \begin{equation}
        \label{temp3_1}
        \frac{1}{2}(v^2)_t + (v+\bar{u})D v v + a \bar{u}_x v^2 + |p|^2+|\Div p|^2+ \Div (vp-p\Div p)  = 0.
    \end{equation}
    Integrating \eqref{temp3_1} over $\R\times(0,t)$ gives
    \begin{equation}
        \label{temp3_2}
        \frac{1}{2}\norm{v}^2 + \int_{0}^{t} \int_{\R}\left((v+\bar{u})D v v + a \bar{u}_x v^2\right)\d x\d y\d\tau+\int_{0}^{t}\left(\norm{\Div p}^2+\norm{p}^2\right)\d \tau= \frac{1}{2}\norm{v_0}^2,
    \end{equation}
    where we have used the identity
    \begin{equation}\label{temp3_0}
        \int_{0}^{t}\int_{\R}\Div (vp-p\Div p)\d x\d y\d\tau=0.
    \end{equation}
    Integration by parts and Lemma \ref{smooth_approximation_properties1} yield the following estimate for the second term in \eqref{temp3_2}
    \begin{equation}
        \label{temp3_3}
        \begin{aligned}[b]
            &\int_{0}^{t} \int_{\R}\left((v+\bar{u})D v v + a \bar{u}_x v^2\right)\d x\d y\d\tau\\
            =&\int_{0}^{t} \int_{\R}\left(\frac{1}{3}D(v^3)+\frac{1}{2}\bar{u}D(v^2)+ a \bar{u}_x v^2\right)\d x\d y\d\tau\\
            =&\frac{a}{2}\int_{0}^{t}\norm{\sqrt{\bar{u}_x}v}^2\d\tau\ge 0.
        \end{aligned}
    \end{equation}
    Combining \eqref{temp3_2} and \eqref{temp3_3} gives \eqref{1energy1}.
\end{proof}

\begin{lemma}\label{lemma_energy2}
    Under the assumptions of Lemma \ref{a_priori1}, let $T>0$ be arbitrary and suppose that $(v,p)$ solves the Cauchy problem \eqref{reformulated_problem1} on $[0,T]$. Then for any $t\in[0,T]$, we have
    \begin{equation}
        \label{1energy2}
        \norm{\nabla v}^2 + \int_0^t \left(  \norm{\nabla v}^2+\norm{\nabla \Div p}^2+\norm{\nabla  p}^2 \right)\d\tau \le C.
    \end{equation}
\end{lemma}
\begin{proof}
    To derive the first-order energy estimates, we first estimate the energy of the directional derivative $Dv$ and then use this estimate to control the energy of the tangential derivative $v_y$. Combining the two estimates gives the energy estimate for the normal derivative $v_x$. We start with the directional derivative because it preserves the structure of the system needed to close the estimates. Differentiating \eqref{reformulated_problem1} in the direction $D$ gives
    \begin{equation}
        \label{Dv}
        \begin{cases}
            (Dv)_t + (Dv + a\bar{u}_x) Dv + (v+\bar{u}) D^2 v + a^2 \bar{u}_{xx} v + a\bar{u}_x Dv + \Div Dp = 0, \\
            -\nabla \Div Dp + Dp + \nabla Dv = 0.
        \end{cases}
    \end{equation}
    We multiply $\eqref{Dv}_1$ by $Dv$ and take the inner product of $\eqref{Dv}_2$ with $Dp$. Adding and integrating over $\R$, we obtain
    \begin{equation}
        \label{temp3_5}
        \begin{aligned}[b]
            &\frac{1}{2}\dt\norm{Dv}^2+ \int_{\R}\left( (Dv+a\bar{u}_x)|Dv|^2 + (v+\bar{u}) D^2 v Dv + a\bar{u}_x |Dv|^2 \right)\d x\d y \\
            &+ \norm{\Div Dp}^2 + \norm{Dp}^2 + \int_{\R}a^2\bar{u}_{xx} v Dv\d x\d y=0,
        \end{aligned}
    \end{equation}
    where we have used the identity
    \begin{equation}
        \label{temp3_6}
        \int_{\R}\Div\left(DpDv-Dp\Div Dp\right)\d x\d y=0.
    \end{equation}
    Integration by parts and \eqref{monotonicity} yield the following estimate for the second term in \eqref{temp3_5}
    \begin{equation}
        \label{temp3_7}
        \begin{aligned}[b]
            &\int_{\R}\left( (Dv+a\bar{u}_x)|Dv|^2 + (v+\bar{u}) D^2 v Dv + a\bar{u}_x |Dv|^2 \right)\d x\d y\\
            =& \int_{\R}\left( \frac{1}{2}(Dv+a\bar{u}_x) |Dv|^2 + a\bar{u}_x |Dv|^2 \right)\d x\d y\\
            \ge& a \norm{\sqrt{\bar{u}_x} Dv}^2\ge 0.
        \end{aligned}
    \end{equation}
    Taking the inner product of $\eqref{reformulated_problem1}_2$ with the constant vector $(a,b)$ gives
    \begin{equation}
        \label{temp3_8}
        -\Div Dp+a p_1 + b p_2 + Dv = 0.
    \end{equation}
    Using \eqref{temp3_8}, we estimate the last term in \eqref{temp3_5} as follows
    \begin{equation}
        \label{temp3_9}
        \begin{aligned}[b]
            \left|\int_{\R} a^2\bar{u}_{xx} v Dv\d x\d y\right| &= \left|\int_{\R} a^2\bar{u}_{xx} v \left( \Div Dp - a p_1 - b p_2 \right)\d x\d y\right| \\
            &\le \frac{1}{2} \norm{\Div Dp}^2 + C\left( \|\bar{u}_{xx}\|_{L^\infty(\mathbb{R})}^2 \|v\|^2 + \|p\|^2 \right)\\
            &\le  \frac{1}{2} \norm{\Div Dp}^2 + C\left(\norm{\bar{u}_{xx}}^2_{H^1(\mathbb{R})} \norm{v}^2 + \norm{p}^2 \right).
        \end{aligned}
    \end{equation}
    Combining Lemma \ref{smooth_approximation_properties1} with \eqref{temp3_5}, \eqref{temp3_7} and \eqref{temp3_9} and integrating over $(0,t)$, we obtain
    \begin{equation}
        \label{temp3_10}
        \norm{Dv}^2 + \int_{0}^{t}\left( \norm{\Div Dp}^2 + \norm{Dp}^2 \right)\d\tau \le C,
    \end{equation}
    where we have used the basic energy estimate \eqref{1energy1}. Combining \eqref{1energy1}, \eqref{temp3_8} and \eqref{temp3_10} gives
    \begin{equation}
        \label{temp3_11}
        \int_{0}^{t}\norm{ Dv}^2 \d \tau \le C \int_{0}^{t}\left( \norm{\Div Dp}^2 + \norm{p}^2 \right)\d \tau\le C.
    \end{equation}

    We next estimate the energy of the tangential derivative $v_y$. Differentiating \eqref{reformulated_problem1} with respect to $y$ gives
    \begin{equation}
        \label{vy}
        \begin{cases}
            v_{yt} +  v_y Dv + (v+\bar{u})Dv_{y} + a\bar{u}_x v_y + \Div p_y = 0, \\
            -\nabla \Div p_y + p_y + \nabla v_y = 0.
        \end{cases}
    \end{equation}
    We multiply $\eqref{vy}_1$ by $v_y$ and take the inner product of $\eqref{vy}_2$ with $p_y$. Adding and integrating over $\R$, we obtain
    \begin{equation}\label{temp3_12}
        \begin{aligned}[b]
            &\frac{1}{2}\dt\norm{v_y}^2 + \int_{\R} \left( Dv v_y^2 +(v+\bar{u})D v_y v_y   + a\bar{u}_x v_y^2 \right) \d x\d y+ \norm{\Div p_y}^2 + \norm{p_y}^2 = 0,
        \end{aligned}
    \end{equation}
    where we have used the identity
    \begin{equation}\label{temp3_001}
        \int_{\R} \Div\left( p_yv_y-p_y\Div p_y\right) \d x\d y =0.
    \end{equation}
    Integration by parts and \eqref{monotonicity} yield the following estimate for the second term in \eqref{temp3_12}
    \begin{equation}
        \label{temp3_13}
            \int_{\R} \left( Dv v_y^2 +(v+\bar{u})D v_y v_y +   a\bar{u}_x v_y^2 \right) \d x\d y=\int_{\R} \frac{1}{2}(Dv+a\bar{u}_x) v_y^2\d x\d y \ge 0.
    \end{equation}
    Combining \eqref{temp3_12} and \eqref{temp3_13} and integrating over $(0,t)$, we obtain
    \begin{equation}
        \label{temp3_14}
        \norm{v_y}^2 + \int_{0}^{t} \left( \norm{\Div p_y}^2 + \norm{p_y}^2 \right) \d \tau\le C.
    \end{equation}
    Combining \eqref{1energy1} and \eqref{temp3_14} with the second component of $\eqref{reformulated_problem1}_2$ gives
    \begin{equation}
        \label{temp3_15}
        \int_{0}^{t} \norm{ v_y}^2 \d \tau\le C\int_{0}^{t} \left( \norm{\Div p_y}^2 + \norm{p}^2 \right) \d\tau\le C.
    \end{equation}
    Combining \eqref{temp3_10}, \eqref{temp3_11}, \eqref{temp3_14} and \eqref{temp3_15} yields the desired estimate \eqref{1energy2}.
\end{proof}

\begin{lemma}\label{lemma_energy3}
    Under the assumptions of Lemma \ref{a_priori1}, let $T>0$ be arbitrary and suppose that $(v,p)$ solves the Cauchy problem \eqref{reformulated_problem1} on $[0,T]$. Then for any $t\in[0,T]$, we have
    \begin{equation}
        \label{1energy3}
        \norm{\nabla^2 v}^2 + \int_{0}^{t} \left( \norm{\nabla^2 v}^2+ \norm{\nabla^2 \Div p}^2 + \norm{\nabla^2 p}^2  \right)\d \tau \le C.
    \end{equation}
\end{lemma}
\begin{proof}
    To derive the second-order energy estimates, we estimate the energies of $D^2v$, $Dv_y$ and $v_{yy}$ in turn. Combining these estimates gives the desired energy bound for all second-order derivatives $\nabla^2v$. Differentiating \eqref{Dv} with the operator $D$ gives
    \begin{equation}
        \label{D2v}
        \begin{cases}
            \begin{aligned}
                D^2 v_t &+ (D^2 v + a^2\bar{u}_{xx}) Dv + 2(Dv + a\bar{u}_x) D^2 v + (v+\bar{u}) D^3 v \\
                &+ a^3 \bar{u}_{xxx} v + 2a^2\bar{u}_{xx} Dv + a\bar{u}_x D^2 v + \Div D^2 p = 0,
            \end{aligned} \\
            -\nabla \Div D^2 p + D^2 p + \nabla D^2 v = 0.
        \end{cases}
    \end{equation}
    Multiplying $\eqref{D2v}_1$ by $D^2v$, taking the inner product of $\eqref{D2v}_2$ with $D^2p$,  adding and integrating over $\R$, we obtain
    \begin{equation}
        \label{temp3_16}
        \begin{aligned}[b]
            &\frac{1}{2}\dt\norm{D^2 v}^2 + \int_{\R}\left(3(Dv+a\bar{u}_x)|D^2 v|^2 + (v+\bar{u}) D^3 v D^2 v\right) \d x\d y\\
            & + \|\Div D^2 p\|^2 + \|D^2 p\|^2 +\int_{\R}\left(3a^2 \bar{u}_{xx} Dv  D^2 v + a^3 \bar{u}_{xxx} v D^2 v \right)\d x\d y=0,
        \end{aligned}
    \end{equation}
    where we have used the identity
    \begin{equation}
        \label{temp3_17}
        \int_{\R}\Div\left(D^2pD^2v-D^2p\Div D^2p\right)\d x\d y=0.
    \end{equation}
    Integration by parts and \eqref{monotonicity} yield the following estimate for the second term in \eqref{temp3_16}
    \begin{equation}
        \label{temp3_18}
            \int_{\R}\left( 3(Dv+a\bar{u}_x)|D^2 v|^2 + (v+\bar{u}) D^3 v D^2 v \right)\d x\d y= \frac{5}{2}\int_{\R}(Dv+a\bar{u}_x)|D^2 v|^2 \d x\d y\ge 0.
    \end{equation}
    Applying $D$ to \eqref{temp3_8} gives
    \begin{equation}
        \label{temp3_19}
        -D^2 \Div p + a D p_1 + b D p_2 + D^2 v = 0.
    \end{equation}
    Using \eqref{temp3_19}, we estimate the last term in \eqref{temp3_16} as follows
    \begin{equation}
        \label{temp3_20}
        \begin{aligned}
            [b]
            &\left|\int_{\R}\left(3a^2 \bar{u}_{xx} Dv D^2 v + a^3 \bar{u}_{xxx} v D^2 v\right)\d x\d y\right|\\
            =&\left|\int_{\R}\left(3a^2 \bar{u}_{xx} Dv + a^3 \bar{u}_{xxx} v \right)\left(D^2\Div p -aDp_1-bDp_2\right)\d x\d y\right|\\
            \le& \frac{1}{2}\norm{\Div D^2 p}^2+ C\left(\norm{\bar{u}_{xxx}}_{L^\infty(\mathbb{R})}^2 \norm{v}^2+\norm{Dv}^2+\norm{Dp}^2\right) \\
            \le& \frac{1}{2}\norm{\Div D^2 p}^2+ C\left(\norm{\bar{u}_{xxx}}_{H^1(\mathbb{R})}^2 \norm{v}^2+\norm{Dv}^2+\norm{Dp}^2\right).
        \end{aligned}
    \end{equation}
    Combining Lemma \ref{smooth_approximation_properties1} with \eqref{temp3_16}, \eqref{temp3_18} and \eqref{temp3_20},  integrating over $(0,t)$ and using \eqref{temp3_19} and \eqref{1energy2}, we obtain
    \begin{equation}
        \label{D2v_energy}
        \norm{D^2 v}^2 + \int_0^t\left(\norm{D^2 v}^2 + \norm{\Div D^2 p}^2 + \norm{D^2 p}^2\right)\d \tau \le C.
    \end{equation}

    We next estimate the energy of $Dv_y$. Differentiating \eqref{Dv} with respect to $y$ gives
    \begin{equation}
        \label{Dvy}
        \begin{cases}
            \begin{aligned}
                (Dv_y)_t &+ Dv_y Dv + (Dv+a\bar{u}_x) Dv_y + v_y D^2 v + (v+\bar{u})D^2 v_y \\
                &+ a^2 \bar{u}_{xx} v_y + a\bar{u}_x Dv_y + \Div Dp_y = 0,
            \end{aligned} \\
            -\nabla \Div Dp_y + Dp_y + \nabla Dv_y = 0.
        \end{cases}
    \end{equation}
    We multiply $\eqref{Dvy}_1$ by $Dv_y$ and take the inner product of $\eqref{Dvy}_2$ with $Dp_y$. Adding and integrating over $\R$, we obtain
    \begin{equation}
        \label{temp3_21}
        \begin{aligned}[b]
            &\frac{1}{2}\dt\norm{Dv_y}^2 + \int_{\R}\left( 2(Dv+a\bar{u}_x)|Dv_y|^2 +(v+\bar{u})D^2 v_yDv_y\right)\d x\d y \\
            &+ \norm{\Div Dp_y}^2 + \norm{Dp_y}^2+\int_{\R}\left(v_y D^2 v  Dv_y  + a^2 \bar{u}_{xx} v_y Dv_y \right)\d x\d y = 0,
        \end{aligned}
    \end{equation}
    where we have used the identity
    \begin{equation}\label{temp3_002}
        \int_{\R}\Div\left(Dp_yDv_y-Dp_y\Div Dp_y\right)\d x\d y=0.
    \end{equation}
    Integration by parts and \eqref{monotonicity} yield the following estimate for the second term in \eqref{temp3_21}
    \begin{equation}
        \label{temp3_22}
            \int_{\R}\left( 2(Dv+a\bar{u}_x)|Dv_y|^2 +(v+\bar{u})D^2 v_yDv_y \right)\d x\d y= \frac{3}{2}\int_{\R}(Dv+a\bar{u}_x)|D v_y|^2 \d x\d y\ge 0.
    \end{equation}
    Differentiating \eqref{temp3_8} with respect to $y$ gives
    \begin{equation}
        \label{temp3_23}
        -\Div Dp_y + a p_{1y} + b p_{2y} + Dv_y = 0.
    \end{equation}
    Using \eqref{temp3_23}, \eqref{v_xy_boundedness} and Lemma \ref{smooth_approximation_properties1}, we estimate the last term in \eqref{temp3_21} as follows
    \begin{equation}
        \label{temp3_24}
        \begin{aligned}
            [b]
            &\left|\int_{\R}\left(v_y D^2 v  Dv_y  + a^2 \bar{u}_{xx} v_y Dv_y \right)\d x\d y\right|\\
            =&\left|\int_{\R}\left(v_y D^2 v   + a^2 \bar{u}_{xx} v_y  \right)\left(D\Div p_y -ap_{1y}-bp_{2y}\right)\d x\d y\right|\\
            \le& \frac{1}{2}\norm{D\Div p_y}^2+ C\left(\norm{D^2v}^2+\norm{\nabla v}^2+\norm{\nabla p}^2\right).
        \end{aligned}
    \end{equation}
    Combining \eqref{temp3_21}, \eqref{temp3_22} and \eqref{temp3_24} and integrating over $(0,t)$, we use \eqref{temp3_23}, \eqref{D2v_energy} and \eqref{1energy2} to obtain
    \begin{equation}
        \label{Dvy_energy}
        \norm{D v_y}^2 + \int_0^t\left(\norm{D v_y}^2 + \norm{\Div D p_y}^2 + \norm{D p_y}^2\right)\d \tau \le C.
    \end{equation}

    We next estimate the energy of $v_{yy}$. Differentiating \eqref{vy} with respect to $y$ gives
    \begin{equation}
        \label{vyy}
        \begin{cases}
            v_{yyt} +v_{yy} Dv + 2v_y Dv_{y} + (v+\bar{u})Dv_{yy} + a\bar{u}_x v_{yy} + \Div p_{yy} = 0,\\
            -\nabla \Div p_{yy} + p_{yy} + \nabla v_{yy} = 0.
        \end{cases}
    \end{equation}
    Multiplying $\eqref{vyy}_1$ by $v_{yy}$,  taking the inner product of $\eqref{vyy}_2$ with $p_{yy}$,  adding and integrating over $\R$, we obtain
    \begin{equation}
        \label{temp3_25}
        \begin{aligned}[b]
            &\frac{1}{2}\dt\norm{v_{yy}}^2 + \int_{\R}\left( (Dv+a\bar{u}_x)|v_{yy}|^2+(v+\bar{u})Dv_{yy}v_{yy}\right)\d x\d y\\
            &+ \norm{\Div p_{yy}}^2 + \norm{p_{yy}}^2+ 2\int_{\R}v_yDv_yv_{yy}\d x\d y= 0,
        \end{aligned}
    \end{equation}
    where we have used the identity
    \begin{equation}\label{temp3_003}
        \int_{\R}\Div\left(p_{yy}v_{yy}-p_{yy}\Div p_{yy}\right)\d x\d y=0.
    \end{equation}
    Integration by parts and \eqref{monotonicity} yield the following estimate for the second term in \eqref{temp3_25}
    \begin{equation}
        \label{temp3_26}
            \int_{\R}\left( (Dv+a\bar{u}_x)|v_{yy}|^2 +(v+\bar{u})D v_{yy}v_{yy} \right)\d x\d y= \frac{1}{2}\int_{\R}(Dv+a\bar{u}_x)| v_{yy}|^2 \d x\d y\ge 0.
    \end{equation}
    Differentiating the second component of $\eqref{reformulated_problem1}_2$ with respect to $y$ gives
    \begin{equation}
        \label{temp3_27}
        -\Div p_{yy} + p_{2y} + v_{yy} = 0.
    \end{equation}
    Using \eqref{temp3_27} and \eqref{v_xy_boundedness}, we estimate the last term in \eqref{temp3_25} as follows
    \begin{equation}
        \label{temp3_28}
        \begin{aligned}
            [b]
            \left|2\int_{\R}v_yDv_yv_{yy}\d x\d y\right|=& \left|2\int_{\R}v_yDv_y\left( \Div p_{yy} - p_{2y} \right)\d x\d y\right|\\
            \le& \frac{1}{2}\norm{\Div p_{yy}}^2 + C\left(\norm{\nabla p}^2 + \norm{Dv_y}^2\right).
        \end{aligned}
    \end{equation}
    Combining \eqref{temp3_25}, \eqref{temp3_26} and \eqref{temp3_28} and integrating over $(0,t)$, we use \eqref{temp3_27}, \eqref{Dvy_energy} and \eqref{1energy2} to obtain
    \begin{equation}
        \label{vyy_energy}
        \norm{ v_{yy}}^2 + \int_0^t\left(\norm{ v_{yy}}^2 + \norm{\Div  p_{yy}}^2 + \norm{ p_{yy}}^2\right)\d \tau \le C.
    \end{equation}
    Finally, combining \eqref{D2v_energy}, \eqref{Dvy_energy} and \eqref{vyy_energy} gives \eqref{1energy3}.
\end{proof}

\begin{lemma}\label{lemma_energy4}
    Under the assumptions of Lemma \ref{a_priori1}, let $T>0$ be arbitrary and suppose that $(v,p)$ solves the Cauchy problem \eqref{reformulated_problem1} on $[0,T]$. Then for any $t\in[0,T]$, we have
    \begin{equation}
        \label{1energy4}
        \norm{\nabla^3 v}^2 + \int_{0}^{t} \left( \norm{\nabla^3 v}^2+ \norm{\nabla^3 \Div p}^2 + \norm{\nabla^3 p}^2  \right)\d \tau \le C.
    \end{equation}
\end{lemma}
\begin{proof}
    To derive the third-order energy estimates, we first estimate the energies of $D^3v$, $D^2v_y$, $Dv_{yy}$ and $v_{yyy}$ separately. We then add these estimates to close the energy argument. Together, they give the energy estimate for all third-order derivatives $\nabla^3v$. Differentiating \eqref{D2v} with the operator $D$ gives
    \begin{equation}
        \label{D3v}
        \begin{cases}
            \begin{aligned}
            (&D^3 v)_t + (D^3 v + a^3 \bar{u}_{xxx}) Dv + 3(D^2 v + a^2 \bar{u}_{xx}) D^2 v + 3(Dv + a\bar{u}_x) D^3 v  \\
            &+ (v+\bar{u}) D^4 v+ a^4 \bar{u}_{xxxx} v + 3 a^3 \bar{u}_{xxx} Dv + 3 a^2 \bar{u}_{xx} D^2 v + a \bar{u}_x D^3 v + \Div D^3 p = 0,
            \end{aligned} \\
        -\nabla \Div D^3 p + D^3 p + \nabla D^3 v = 0.
        \end{cases}
    \end{equation}
    Multiplying $\eqref{D3v}_1$ by $D^3v$, taking the inner product of $\eqref{D3v}_2$ with $D^3p$,  adding and integrating over $\R$, we obtain
    \begin{equation}
        \label{temp3_29}
        \begin{aligned}[b]
            &\frac{1}{2}\dt\norm{D^3 v}^2 + \int_{\R}\left(4(Dv+a\bar{u}_x)|D^3 v|^2 + (v+\bar{u}) D^4 v D^3 v\right) \d x\d y\\
            & + \norm{\Div D^3 p}^2 + \norm{D^3 p}^2 +3\int_{\R} |D^2 v|^2  D^3 v\d x\d y\\
            &+\int_{\R}\left(a^4 \bar{u}_{xxxx} v  D^3 v +4a^3 \bar{u}_{xxx} Dv D^3 v + 6 a^2 \bar{u}_{xx}D^2 v D^3 v \right)\d x\d y=0,
        \end{aligned}
    \end{equation}
    where we have used the identity
    \begin{equation}
        \label{temp3_30}
        \int_{\R}\Div\left(D^3pD^3v-D^3p\Div D^3p\right)\d x\d y=0.
    \end{equation}
    Integration by parts and \eqref{monotonicity} yield the following estimate for the second term in \eqref{temp3_29}
    \begin{equation}
        \label{temp3_31}
            \int_{\R}\left( 4(Dv+a\bar{u}_x)|D^3 v|^2 + (v+\bar{u}) D^4 v D^3 v \right)\d x\d y= \frac{7}{2}\int_{\R}(Dv+a\bar{u}_x)|D^3 v|^2 \d x\d y\ge 0.
    \end{equation}
    Integration by parts gives the following estimate for the penultimate term in \eqref{temp3_29}
    \begin{equation}
        \label{temp3_32}
            3\int_{\R} |D^2 v|^2  D^3 v\d x\d y=\int_{\R} D\left((D^2 v)^3\right)\d x\d y=0.
    \end{equation}
    Applying $D$ to \eqref{temp3_19} gives
    \begin{equation}
        \label{temp3_33}
        -D^3 \Div p + a D^2 p_1 + b D^2 p_2 + D^3 v = 0.
    \end{equation}
    Using \eqref{temp3_33}, we estimate the last term in \eqref{temp3_29} as follows
    \begin{equation}
        \label{temp3_34}
        \begin{aligned}
            [b]
            &\left|\int_{\R}\left(a^4 \bar{u}_{xxxx} v  D^3 v +4a^3 \bar{u}_{xxx} Dv D^3 v + 6 a^2 \bar{u}_{xx}D^2 v D^3 v\right)\d x\d y\right|\\
            =&\left|\int_{\R}\left(a^4 \bar{u}_{xxxx} v  +4a^3 \bar{u}_{xxx} Dv  + 6 a^2 \bar{u}_{xx}D^2 v \right)\left(D^3 \Div p - a D^2 p_1 - b D^2 p_2 \right)\d x\d y\right|\\
            \le& \frac{1}{2}\norm{ D^3\Div p }^2+ C\left(\norm{\bar{u}_{xxxx}}_{L^2_x(\mathbb{R})}^2 \sup_{x\in\mathbb{R}}\norm{v}^2_{L^2_y(\mathbb{R})}+\norm{Dv}^2+\norm{D^2v}^2+\norm{D^2p}^2\right) \\
            \le& \frac{1}{2}\norm{ D^3\Div p }^2+ C\left( \norm{\bar{u}_{xxxx}}^2_{L^2(\mathbb{R})}\norm{v}^2_{H^1}+\norm{Dv}^2+\norm{D^2v}^2+\norm{D^2p}^2\right).
        \end{aligned}
    \end{equation}
    Combining Lemma \ref{smooth_approximation_properties1} with \eqref{temp3_29}, \eqref{temp3_31}, \eqref{temp3_32} and \eqref{temp3_34},  integrating over $(0,t)$ and using \eqref{1energy1}, \eqref{1energy2}, \eqref{1energy3} and \eqref{temp3_33}, we obtain
    \begin{equation}
        \label{D3v_energy}
        \norm{D^3 v}^2 + \int_0^t\left(\norm{D^3v}^2+ \norm{\Div D^3 p}^2 + \norm{D^3 p}^2\right)\d \tau \le C.
    \end{equation}

    We next estimate the energy of $D^2v_y$. Differentiating \eqref{D2v} with respect to $y$ gives
    \begin{equation}
        \label{D2vy}
        \begin{cases}
        \begin{aligned}
            (D^2& v_y)_t + (D^2 v + a^2 \bar{u}_{xx}) D v_y + 2(Dv + a \bar{u}_x) D^2 v_y + (v+\bar{u}) D^3 v_y + D^2 v_y  Dv \\
            &+ 2 D v_y  D^2 v + v_y D^3 v + a^3 \bar{u}_{xxx} v_y + 2 a^2 \bar{u}_{xx} D v_y + a \bar{u}_x D^2 v_y + \Div D^2 p_y = 0,
        \end{aligned} \\
        -\nabla \Div D^2 p_y + D^2 p_y + \nabla D^2 v_y = 0.
        \end{cases}
    \end{equation}
    Multiplying $\eqref{D2vy}_1$ by $D^2v_y$,  taking the inner product of $\eqref{D2vy}_2$ with $D^2p_y$, adding and integrating over $\R$, we obtain
    \begin{equation}
        \label{temp3_35}
        \begin{aligned}[b]
            &\frac{1}{2}\dt\norm{D^2v_y}^2 + \int_{\R}\left( 3(Dv+a\bar{u}_x)|D^2v_y|^2 +(v+\bar{u})D^3v_yD^2v_y\right)\d x\d y \\
            &+ \norm{\Div D^2p_y}^2 + \norm{D^2p_y}^2+\int_{\R}3 D^2 v D v_y D^2 v_y\d x\d y\\
            &+\int_{\R}\left( 3a^2 \bar{u}_{xx} D v_y D^2 v_y + v_y D^3 v D^2 v_y + a^3 \bar{u}_{xxx} v_y D^2 v_y\right)\d x\d y = 0,
        \end{aligned}
    \end{equation}
    where we have used the identity
    \begin{equation}\label{temp3_004}
        \int_{\R}\Div\left(D^2p_yD^2v_y-D^2p_y\Div D^2p_y\right)\d x\d y=0.
    \end{equation}
    Integration by parts and \eqref{monotonicity} yield the following estimate for the second term in \eqref{temp3_35}
    \begin{equation}
        \label{temp3_36}
        \begin{aligned}
            [b]
            &\int_{\R}\left(3(Dv+a\bar{u}_x)|D^2v_y|^2 +(v+\bar{u})D^3v_yD^2v_y\right)\d x\d y\\
            = &\frac{5}{2}\int_{\R}(Dv+a\bar{u}_x)|D^2 v_y|^2 \d x\d y\ge 0.
        \end{aligned}
    \end{equation}
    Integration by parts and the Gagliardo--Nirenberg inequality give the following estimate for the penultimate term in \eqref{temp3_35}
    \begin{equation}
        \label{temp3_39}
        \begin{aligned}[b]
            \left|\int_{\R}3 D^2 v D v_y D^2 v_y\d x\d y\right|&= \left|\frac{3}{2}\int_{\R} D^3 v |D v_y|^2\d x\d y\right|\\
            &\le C\norm{D^3v}\norm{Dv_y}^2_{L^4}\\
            &\le C\norm{D^3v}\norm{Dv_y}\norm{\nabla Dv_y}\\
            &\le C \norm{D^3v}\left(\norm{D^2v_y}+\norm{Dv_{yy}}\right)\\
            &\le \varepsilon\left(\norm{ D^2v_y}^2+\norm{Dv_{yy}}^2\right)+C\varepsilon^{-1}\norm{D^3v}^2,
        \end{aligned}
    \end{equation}
    where $\varepsilon<1$ is a small parameter. Using \eqref{v_xy_boundedness} and Lemma \ref{smooth_approximation_properties1}, we estimate the last term in \eqref{temp3_35} as follows
    \begin{equation}
        \label{temp3_40}
        \begin{aligned}
            [b]
            &\left|\int_{\R}\left(3a^2 \bar{u}_{xx} D v_y D^2 v_y + v_y D^3 v D^2 v_y + a^3 \bar{u}_{xxx} v_y D^2 v_y  \right)\d x\d y\right|\\
            \le& \frac{1}{2}\norm{D^2v_y}^2+ C\left(\norm{Dv_y}^2+\norm{D^3 v}^2+\norm{v_y}^2\right).
        \end{aligned}
    \end{equation}
    Differentiating \eqref{temp3_19} with respect to $y$ gives
    \begin{equation}
        \label{temp3_37}
        -\Div D^2p_y + a Dp_{1y} + b Dp_{2y} + D^2v_y = 0.
    \end{equation}
    Combining \eqref{temp3_35}, \eqref{temp3_36}, \eqref{temp3_39} and \eqref{temp3_40}, integrate over $(0,t)$ and using \eqref{temp3_37}, \eqref{D3v_energy} and \eqref{1energy3}, we obtain
    \begin{equation}
        \label{D2vy_energy}
        \begin{aligned}
            [b]
            &\norm{D ^2v_y}^2 + \int_0^t\left(\norm{D^2 v_y}^2 + \norm{\Div D^2 p_y}^2 + \norm{D^2 p_y}^2\right)\d \tau \\
            \le& C+C\varepsilon\int_{0}^{t}\left(\norm{ D^2v_y}^2+\norm{Dv_{yy}}^2\right)\d\tau.
        \end{aligned}
    \end{equation}

    We next estimate the energy of $Dv_{yy}$. Differentiating \eqref{Dvy} with respect to $y$ gives
    \begin{equation}
        \label{Dvyy}
        \begin{cases}
            \begin{aligned}
                (D v_{yy})_t &+ (Dv + a \bar{u}_x) D v_{yy} + (v+\bar{u}) D^2 v_{yy} + Dv \cdot D v_{yy} + v_{yy} D^2 v \\
                &+ 2 |D v_y|^2 + 2 v_y D^2 v_y + a^2 \bar{u}_{xx} v_{yy} + a \bar{u}_x D v_{yy} + \Div D p_{yy} = 0,
            \end{aligned} \\
            -\nabla \Div D p_{yy} + D p_{yy} + \nabla D v_{yy} = 0.
            \end{cases}
    \end{equation}
    Multiplying $\eqref{Dvyy}_1$ by $Dv_{yy}$, taking the inner product of $\eqref{Dvyy}_2$ with $Dp_{yy}$,  adding and integrating over $\R$, we obtain
    \begin{equation}
        \label{temp3_41}
        \begin{aligned}[b]
            &\frac{1}{2}\dt\norm{Dv_{yy}}^2 + \int_{\R}\left( 2(Dv+a\bar{u}_x)|Dv_{yy}|^2+(v+\bar{u})D^2v_{yy}Dv_{yy}\right)\d x\d y\\
            &+ \norm{D\Div p_{yy}}^2 + \norm{Dp_{yy}}^2+\int_{\R}\left( 2 |D v_y|^2 D v_{yy} + v_{yy} D^2 v D v_{yy} \right) \d x\d y\\
            &+\int_{\R}\left( 2 v_y D^2 v_y D v_{yy} + a^2 \bar{u}_{xx} v_{yy} D v_{yy}\right) \d x\d y= 0,
        \end{aligned}
    \end{equation}
    where we have used the identity
    \begin{equation}\label{temp3_005}
        \int_{\R}\Div\left(Dp_{yy}Dv_{yy}-Dp_{yy}\Div D p_{yy}\right)\d x\d y=0.
    \end{equation}
    Integration by parts and \eqref{monotonicity} yield the following estimate for the second term in \eqref{temp3_41}
    \begin{equation}
        \label{temp3_42}
        \begin{aligned}[b]
            &\int_{\R}\left( 2(Dv+a\bar{u}_x)|Dv_{yy}|^2 +(v+\bar{u})D^2 v_{yy}Dv_{yy} \right)\d x\d y\\
            =& \frac{3}{2}\int_{\R}(Dv+a\bar{u}_x)| Dv_{yy}|^2 \d x\d y\ge 0.
        \end{aligned}
    \end{equation}
    Integration by parts, the Gagliardo--Nirenberg inequality, \eqref{1energy3} and \eqref{D2vy_energy} give the following estimate for the penultimate term in \eqref{temp3_41}
    \begin{equation}
        \label{temp3_44}
        \begin{aligned}[b]
            &\left|\int_{\R}\left(2 |D v_y|^2 D v_{yy} + v_{yy} D^2 v D v_{yy}\right)\d x\d y\right|\\=& \left|\int_{\R}\left( \frac{2}{3}\left((D v_y)^3\right)_y-\frac{1}{2}D^3vv_{yy}^2\right)\d x\d y\right|\\
            \le& C\norm{D^3v}\norm{v_{yy}}^2_{L^4}\\
            \le& C\norm{D^3v}\norm{v_{yy}}\norm{ \nabla v_{yy}}\\
            \le& C \norm{D^3v}\left(\norm{Dv_{yy}}+\norm{v_{yyy}}\right)\\
            \le& \varepsilon\left(\norm{Dv_{yy}}^2+\norm{v_{yyy}}^2\right)+C\varepsilon^{-1}\norm{D^3v}^2.
        \end{aligned}
    \end{equation}
    Using Lemma \ref{smooth_approximation_properties1} and \eqref{v_xy_boundedness}, we estimate the last term in \eqref{temp3_41} as follows
    \begin{equation}
        \label{temp3_45}
        \begin{aligned}
            [b]
            &\left|\int_{\R}\left( 2 v_y D^2 v_y D v_{yy} + a^2 \bar{u}_{xx} v_{yy} D v_{yy}\right)\d x\d y\right|\\
            \le& \frac{1}{2}\norm{Dv_{yy}}^2+C\left(\norm{D^2v_y}^2+\norm{v_{yy}}^2\right).
        \end{aligned}
    \end{equation}
    Differentiating \eqref{temp3_23} with respect to $y$ gives
    \begin{equation}
        \label{temp3_38}
        -\Div Dp_{yy} + a p_{1yy} + b p_{2yy} + Dv_{yy} = 0.
    \end{equation}
    Combining \eqref{temp3_41}, \eqref{temp3_42}, \eqref{temp3_44} and \eqref{temp3_45}, integrating over $(0,t)$ and using \eqref{temp3_38}, \eqref{D3v_energy}, \eqref{D2vy_energy} and \eqref{1energy3}, we obtain
    \begin{equation}
        \label{Dvyy_energy}
        \begin{aligned}
            [b]
            &\norm{ Dv_{yy}}^2 + \int_0^t\left(\norm{D v_{yy}}^2 + \norm{\Div D p_{yy}}^2 + \norm{D p_{yy}}^2\right)\d \tau \\
            \le& C+C\varepsilon\int_{0}^{t}\left(\norm{ D^2v_y}^2+\norm{Dv_{yy}}^2+\norm{ v_{yyy}}^2\right)\d\tau.
        \end{aligned}
    \end{equation}

    We next estimate the energy of $v_{yyy}$. Differentiating \eqref{vyy} with respect to $y$ gives
    \begin{equation}
        \label{vyyy}
        \begin{cases}
        \begin{aligned}
            v_{yyyt} +  v_{yyy}Dv + 3  v_{yy}Dv_y + 3 v_y Dv_{yy} + (v+\bar{u}) Dv_{yyy} + a\bar{u}_x v_{yyy} + \Div p_{yyy} = 0,
        \end{aligned} \\
        -\nabla \Div p_{yyy} + p_{yyy} + \nabla v_{yyy} = 0.
        \end{cases}
    \end{equation}
    Multiplying $\eqref{vyyy}_1$ by $v_{yyy}$, taking the inner product of $\eqref{vyyy}_2$ with $p_{yyy}$,  adding and integrating over $\R$, we obtain
    \begin{equation}
        \label{temp3_46}
        \begin{aligned}[b]
            &\frac{1}{2}\dt\norm{v_{yyy}}^2 + \int_{\R}\left( (Dv+a\bar{u}_x)|v_{yyy}|^2+(v+\bar{u})Dv_{yyy}v_{yyy}\right)\d x\d y\\
            &+ \norm{\Div p_{yyy}}^2 + \norm{p_{yyy}}^2+\int_{\R}\left( 3Dv_yv_{yy}v_{yyy}+3v_yDv_{yy}v_{yyy}\right) \d x\d y=0,
        \end{aligned}
    \end{equation}
    where we have used the identity
    \begin{equation}\label{temp3_0005}
        \int_{\R}\Div\left(p_{yyy}v_{yyy}-p_{yyy}\Div  p_{yyy}\right)\d x\d y=0.
    \end{equation}
    Integration by parts and \eqref{monotonicity} yield the following estimate for the second term in \eqref{temp3_46}
    \begin{equation}
        \label{temp3_47}
        \begin{aligned}[b]
            &\int_{\R}\left( (Dv+a\bar{u}_x)|v_{yyy}|^2 +(v+\bar{u})D v_{yyy}v_{yyy} \right)\d x\d y\\
            =& \frac{1}{2}\int_{\R}(Dv+a\bar{u}_x)| v_{yyy}|^2 \d x\d y\ge 0.
        \end{aligned}
    \end{equation}
    Integration by parts, the Gagliardo--Nirenberg inequality, \eqref{1energy3}, \eqref{D2vy_energy} and \eqref{v_xy_boundedness} give the following estimate for the last term in \eqref{temp3_46}
    \begin{equation}
        \label{temp3_48}
        \begin{aligned}[b]
            &\left|\int_{\R}\left( 3Dv_yv_{yy}v_{yyy}+3v_yDv_{yy}v_{yyy}\right)\d x\d y\right|\\
            \le & \left|\frac{3}{2}\int_{\R}Dv_{yy}v_{yy}^2\d x\d y\right|+C\norm{v_y}_{L^\infty}\norm{Dv_{yy}}\norm{v_{yyy}}\\
            \le& C\norm{Dv_{yy}}\norm{v_{yy}}^2_{L^4}+\frac{1}{4}\norm{v_{yyy}}^2+C\norm{Dv_{yy}}^2\\
            \le& \frac{1}{2}\norm{v_{yyy}}^2+C\norm{Dv_{yy}}^2.
        \end{aligned}
    \end{equation}
    Differentiating \eqref{temp3_27} with respect to $y$ gives
    \begin{equation}
        \label{temp3_49}
        -\Div p_{yyy} +p_{2yy} + v_{yyy} = 0.
    \end{equation}
    Combining \eqref{temp3_46}, \eqref{temp3_47} and \eqref{temp3_48}, integrate over $(0,t)$ and using \eqref{temp3_49}, \eqref{D3v_energy}, \eqref{Dvyy_energy} and \eqref{1energy3}, we obtain
    \begin{equation}
        \label{vyyy_energy}
        \begin{aligned}
            [b]
            &\norm{ v_{yyy}}^2 + \int_0^t\left(\norm{ v_{yyy}}^2 + \norm{\Div  p_{yyy}}^2 + \norm{ p_{yyy}}^2\right)\d \tau \\
            \le& C+C\varepsilon\int_{0}^{t}\left(\norm{ D^2v_y}^2+\norm{Dv_{yy}}^2+\norm{ v_{yyy}}^2\right)\d\tau.
        \end{aligned}
    \end{equation}

    Finally, combining \eqref{D3v_energy}, \eqref{D2vy_energy}, \eqref{Dvyy_energy} and \eqref{vyyy_energy} and choosing $\varepsilon$ sufficiently small, we obtain \eqref{1energy4}.
\end{proof}

\begin{lemma}\label{lemma_energy5}
    Under the assumptions of Lemma \ref{a_priori1}, let $T>0$ be arbitrary and suppose that $(v,p)$ solves the Cauchy problem \eqref{reformulated_problem1} on $[0,T]$. Then for any $t\in[0,T]$, we have
    \begin{equation}
        \label{1energy5}
        \begin{aligned}
            [b]
            &\norm{v_t}_{H^2}^2 + \norm{p}_{H^4}^2+\norm{p_t}_{H^3}^2  +\int_{0}^{t}\left( \norm{v_t}_{H^2}^2+ \norm{\nabla^4 p}^2 + \norm{ p_t}_{H^3}^2  \right)\d \tau \le C.
        \end{aligned}
    \end{equation}
\end{lemma}
\begin{proof}
    Taking the curl of $\eqref{reformulated_problem1}_2$ gives $\Curl p=0$, that is, $\partial_x p_2=\partial_y p_1$. Substituting this identity into $\eqref{reformulated_problem1}_2$, we find that $p$ satisfies the elliptic equation
    \begin{equation}\label{temp3_50}
        -\Delta p+p+\nabla v=0.
    \end{equation}
    Elliptic regularity and \eqref{1energy1}, \eqref{1energy2}, \eqref{1energy3} and \eqref{1energy4} give
    \begin{equation}\label{temp3_51}
        \norm{p}^2_{H^4}+\int_{0}^{t}\norm{p}^2_{H^4}\d\tau \le C\left(\norm{\nabla v}^2_{H^2}+\int_{0}^{t}\norm{\nabla v}^2_{H^2}\d\tau \right)\le C.
    \end{equation}
    Using $\eqref{reformulated_problem1}_1$, $\nabla\eqref{reformulated_problem1}_1$, $\nabla^2\eqref{reformulated_problem1}_1$, the estimates \eqref{1energy1}, \eqref{1energy2}, \eqref{1energy3} and \eqref{1energy4} and Lemma \ref{smooth_approximation_properties1}, we obtain
    \begin{equation}
        \label{temp3_52}
        \begin{aligned}
            [b]
            &\norm{v_t}^2_{H^2}+\int_{0}^{t}\norm{v_t}^2_{H^2}\d\tau\le C.
        \end{aligned}
    \end{equation}
    Differentiating \eqref{temp3_50} with respect to $t$ gives
    \begin{equation}
        \label{temp3_53}
        -\Delta p_t+p_t+\nabla v_t=0.
    \end{equation}
    By elliptic regularity and \eqref{temp3_53}, we have
    \begin{equation}
        \label{temp3_54}
        \norm{p_t}^2_{H^3}+\int_{0}^{t}\norm{p_t}^2_{H^3}\d\tau \le C\left(\norm{\nabla v_t}^2_{H^1}+\int_{0}^{t}\norm{\nabla v_t}^2_{H^1}\d\tau \right)\le C.
    \end{equation}
    Combining \eqref{temp3_51}, \eqref{temp3_52} and \eqref{temp3_54} gives \eqref{1energy5}.
\end{proof}

Combining Lemmas \ref{lemma_energy1}, \ref{lemma_energy2}, \ref{lemma_energy3}, \ref{lemma_energy4} and \ref{lemma_energy5} proves Lemma \ref{a_priori1}.

\subsection{Large-Time Behavior}\label{behavior}
In this subsection, we establish the large-time behavior stated in Theorem \ref{main_theorem1}. By Lemma \ref{a_priori1}, we have
\begin{equation}
    \label{temp3_55}
    \begin{aligned}
        [b]
        &\int_{0}^{+\infty}\left|\dt\left(\norm{\nabla^2v}^2+\norm{p}^2\right)\right|\d\tau\\
        \le& 2\int_{0}^{+\infty}\int_{\R}\left|\nabla^2 v\nabla^2v_t+ pp_t\right|\d x\d y\d\tau\\
        \le &C\int_{0}^{+\infty}\left(\norm{\nabla^2 v}^2+\norm{\nabla^2 v_t}^2+\norm{ p}^2+\norm{ p_t}^2\right)\d\tau\le C.
    \end{aligned}
\end{equation}
Lemma \ref{a_priori1} and \eqref{temp3_55} imply
\begin{equation*}
    \norm{\nabla^2v(t)}^2, \quad \norm{p(t)}^2\to 0,\quad t\to+\infty.
\end{equation*}
The Gagliardo--Nirenberg inequality gives
\begin{equation}\label{temp3_56}
    \norm{v}_{L^\infty}+\norm{p}_{L^\infty}\le C\left(\norm{v}^{\frac{1}{2}}\norm{\nabla^2 v}^{\frac{1}{2}}+\norm{p}^{\frac{1}{2}}\norm{\nabla^2 p}^{\frac{1}{2}}\right)\to 0,\quad t\to+\infty.
\end{equation}
By Lemma \ref{smooth_approximation_properties1} and \eqref{temp3_56}, we obtain
\begin{equation*}
    \norm{u-r}_{L^\infty}\le \norm{v}_{L^\infty}+\norm{\bar{u}-r}_{L^\infty}\to 0,
\end{equation*}
\begin{equation*}
    \norm{q}_{L^\infty}\le \norm{p}_{L^\infty}+\norm{\bar{q}}_{L^\infty}\to 0.
\end{equation*}

\section{Initial-Boundary Value Problems}
In this section, we study the stability of planar rarefaction waves for the initial-boundary value problems \eqref{model}, \eqref{ib_data1} and \eqref{model}, \eqref{ib_data2}. For simplicity and to facilitate comparison with the Cauchy problem in Section 3, we retain the same notation for quantities with the same meaning. We also construct an approximate solution by solving a one-dimensional hyperbolic-elliptic coupled system. For the initial-boundary value problem \eqref{model}, \eqref{ib_data1}, let $(\bar{u},\bar{q})(x,t)$ solve the following initial-boundary value problem
\begin{equation}\label{smooth_approximation2}
    \begin{cases}
        \bar{u}_{t}+a\bar{u}\bar{u}_{x}+\bar{q}_{x}=0, \quad x\in\mathbb{R}_+,\; t>0,\\
        -\bar{q}_{xx}+\bar{q}+\bar{u}_{x}=0,\quad x\in\mathbb{R}_+,\; t>0.
    \end{cases}
\end{equation}
The initial and boundary conditions of the first type are
\begin{equation}
    \label{smooth_ib_condition1}
    \begin{cases}
        \bar{u}(x,0)=\bar{u}_{0}(x)\begin{cases}
            =u_-,\quad x=0,\\
            \to u_+,\quad x\to+\infty,
        \end{cases} \quad x\in\mathbb{R}_+,\\
        \bar{u}(0,t)=u_-,\quad \bar{q}(0,t)=0, \quad t>0,
    \end{cases}
\end{equation}
where the initial data $\bar{u}_0$ satisfy the corresponding compatibility conditions at $x=0$. The initial and boundary conditions of the second type are
\begin{equation}
    \label{smooth_ib_condition2}
    \begin{cases}
        \bar{u}(x,0)=\bar{u}_{0}(x)\begin{cases}
            =u_-,\quad x=0,\\
            \to u_+,\quad x\to+\infty,
        \end{cases} \quad x\in\mathbb{R}_+,\\
        \bar{u}(0,t)=u_-,\quad \bar{q}_x(0,t)=0, \quad t>0,
    \end{cases}
\end{equation}
where the initial data $\bar{u}_0$ satisfy the corresponding compatibility conditions at $x=0$.

In view of \cite{hong2026nonlinear} and Remark \ref{remark1}, we summarize the properties of the smooth approximation $(\bar{u},\bar{q})$ to the rarefaction wave in the following lemma.
\begin{lemma}\label{smooth_approximation_properties2}
    Suppose that $0<u_-<u_+$ $($or $0\le u_-< u_+)$, $\bar{u}_0-r_0\in L^2(\mathbb{R}_+)$, $\bar{u}_{0x}\in H^3(\mathbb{R}_+)$ and $\bar{u}_{0x}(x)\ge 0$ for any $x\in \mathbb{R}_+$. Then the initial-boundary value problem \eqref{smooth_approximation2}, \eqref{smooth_ib_condition1} $($or \eqref{smooth_approximation2}, \eqref{smooth_ib_condition2}$)$ admits a unique solution $(\bar{u},\bar{q})$ satisfying
    \begin{equation*}
        \bar{u}-r\in C\left([0,+\infty);L^2(\mathbb{R}_+)\right), \quad \bar{u}_x\in C\left([0,+\infty);H^3(\mathbb{R}_+)\right),\quad \bar{q}\in C\left([0,+\infty);H^5(\mathbb{R}_+)\right).
    \end{equation*}
    In addition, the solution has the following properties:
    \begin{enumerate}
        \item For all $x\in \mathbb{R}_+$ and $t\ge0$, we have
        \begin{equation*}
            u_-\le\bar{u}(x,t)\le u_+,\quad \bar{u}_x(x,t)\ge 0.
        \end{equation*}
        \item For all $t\ge0$, we have
        \begin{equation*}
            \norm{\bar{u}_x}^2_{H^3}+\norm{\bar{u}_t}^2_{H^2}+\int_{0}^{t}\left(\norm{\bar{u}_{xx}}^2_{H^2}+\norm{\bar{u}_{xt}}^2_{H^2}\right)\d\tau\le C.
        \end{equation*}
        \item As $t\to+\infty$, we have
        \begin{equation*}
            \lim_{t\to\infty}\sup_{x\in \mathbb{R}_+}\left(|\bar{u}(x,t)-r(x,t)|+|\bar{q}(x,t)|\right)=0.
        \end{equation*}
    \end{enumerate}
\end{lemma}

\subsection{Reformulation of Problems}
Let
\begin{equation*}
    v=u-\bar{u},\quad p=q-(\bar{q},0).
\end{equation*}
From \eqref{model}, \eqref{ib_data1}, \eqref{ib_data2}, \eqref{smooth_approximation2}, \eqref{smooth_ib_condition1} and \eqref{smooth_ib_condition2}, we obtain the perturbation problem
\begin{equation}\label{reformulated_problem2}
    \begin{cases}
        v_t + (v+\bar{u})D v + a \bar{u}_x v + \Div p = 0,\quad (x,y)\in\Rp,\; t>0, \\
        -\nabla \Div p + p + \nabla v = 0,\quad (x,y)\in\Rp,\; t>0.\\
    \end{cases}
\end{equation}
The initial and boundary conditions of the first type are
\begin{equation}
    \label{reformulated_ib_data1}
    \begin{cases}
        v(x,y,0)=v_0(x,y)=u_0(x,y)-\bar{u}_{0}(x), \quad(x,y)\in \Rp,\\
        v(0,y,t)=0,\quad ap_1(0,y,t)+bp_2(0,y,t)=0,\quad y\in\mathbb{R},\; t>0.
    \end{cases}
\end{equation}
The initial and boundary conditions of the second type are
\begin{equation}
    \label{reformulated_ib_data2}
    \begin{cases}
        v(x,y,0)=v_0(x,y)=u_0(x,y)-\bar{u}_{0}(x), \quad(x,y)\in \Rp,\\
        v(0,y,t)=0,\quad \Div p(0,y,t)=0\quad y\in\mathbb{R},\; t>0.
    \end{cases}
\end{equation}
We now state the local existence results and {\it a priori} estimates for solutions of the initial-boundary value problems \eqref{reformulated_problem2}, \eqref{reformulated_ib_data1} and \eqref{reformulated_problem2}, \eqref{reformulated_ib_data2}.
\begin{lemma}
    [Local existence]\label{local_existence2}
    Under the assumptions of Theorem \ref{main_theorem2} (respectively, Theorem \ref{main_theorem3}), the initial norm $\norm{v_0}_{H^3}$ determines a positive time $T_0$ such that the initial-boundary value problem \eqref{reformulated_problem2}, \eqref{reformulated_ib_data1} (respectively, \eqref{reformulated_problem2}, \eqref{reformulated_ib_data2}) admits a unique solution $(v,p)$ satisfying
    \begin{equation*}
        v\in C\left([0,T_0];H^3(\Rp)\right), \quad p\in C\left([0,T_0];H^4(\Rp)\right).
    \end{equation*}
\end{lemma}
\begin{lemma}
    [A priori estimates]\label{a_priori2}
    Under the assumptions of Theorem \ref{main_theorem2} (respectively, Theorem \ref{main_theorem3}), let $T>0$ be arbitrary and suppose that $(v,p)$ solves the initial-boundary value problem \eqref{reformulated_problem2}, \eqref{reformulated_ib_data1} (respectively, \eqref{reformulated_problem2}, \eqref{reformulated_ib_data2}) on $[0,T]$. Then for any $t\in[0,T]$, we have
    \begin{equation*}
        \begin{aligned}
            &\norm{v}^2_{H^3}+\norm{p}^2_{H^4}+\norm{v_t}^2_{H^2}+\norm{p_t}^2_{H^3}+\int_{0}^{t}\left(\norm{\nabla v}^2_{H^2}+\norm{p}^2_{H^4}+\norm{v_t}^2_{H^2}+\norm{p_t}^2_{H^3}\right)\d\tau\le C,
        \end{aligned}
    \end{equation*}
    where $C$ is independent of $t$ and $T$.
\end{lemma}

A continuity argument extends the local solution given by Lemma \ref{local_existence2} to all time by means of the {\it a priori} estimates in Lemma \ref{a_priori2}, thus establishing global existence. Bounds on the solution and its derivatives, together with directional monotonicity, play a crucial role in the {\it a priori} estimates. Lemmas \ref{boundedness_monotonicity} and \ref{smooth_approximation_properties2} give the following uniform bounds and directional monotonicity property
\begin{equation}\label{v_boundedness2}
    \norm{v(t)}_{L^\infty}\le \norm{u(t)}_{L^\infty}+\norm{\bar{u}(t)}_{L^\infty}\le C,\quad \forall t\ge 0,
\end{equation}
\begin{equation}
    \label{v_xy_boundedness2}
    \norm{\nabla v(t)}_{L^\infty}\le \norm{\nabla u(t)}_{L^\infty}+\norm{\bar{u}_x(t)}_{L^\infty}\le C,\quad \forall t\ge 0,
\end{equation}
\begin{equation}\label{monotonicity2}
    Dv(x,y,t)+a\bar{u}_{x}(x,t)=Du(x,y,t)\ge 0,\quad \forall (x,y)\in \Rp,\; t\ge 0.
\end{equation}

\subsection{A Priori Estimates for the First Type of Boundary Conditions}
The {\it a priori} estimates in this subsection follow the same general argument as for the Cauchy problem. The additional difficulty lies in estimating the boundary terms. In most proofs, we therefore omit the steps common to both problems and focus on the differences.

Before deriving the {\it a priori} estimates, we introduce some notation to simplify the treatment of boundary terms. Set
$$\omega(x,y,t)=v(x,y,t)-\Div p(x,y,t).$$
Equation $\eqref{reformulated_problem2}_2$ gives $\nabla\omega=-p$. Define the differential operator $B=a^2-(a^2+b^2)\partial_y^2$. The following lemma provides the estimates we need at the boundary.
\begin{lemma}
    \label{boundary_estimate}
    Under the assumptions of Lemma \ref{a_priori2}, let $T>0$ be arbitrary and suppose that $(v,p)$ solves the initial-boundary value problem \eqref{reformulated_problem2}, \eqref{reformulated_ib_data1} on $[0,T]$. Then the following identities hold for all $y\in\mathbb{R}$ and $t\in[0,T]$:
    \begin{enumerate}
        \item $\omega(0,y,t)=-\Div p (0,y,t)$.
        \item $D\omega(0,y,t)=0$.
        \item $D^2\omega(0,y,t)=-B\Div p(0,y,t)$.
        \item $D^3\omega(0,y,t)=-2b\partial_yB\Div p(0,y,t)-a^2Dv(0,y,t)$.
        \item $D^4\omega(0,y,t)=2b\partial_yD^3\omega(0,y,t)-B^2\Div p(0,y,t)-a^2D^2v(0,y,t)$.
        \item $u_-Dv(0,y,t)=-\Div p(0,y,t)$.
        \item $u_-D^2v(0,y,t)=-Dv_t(0,y,t)-(Dv(0,y,t))^2-2a\bar{u}_x(0,t)Dv(0,y,t)-\Div Dp(0,y,t)$.
        \item $u_-D^3v(0,y,t)=-D^2v_t(0,y,t)-3\left(Dv(0,y,t)+a\bar{u}_{x}(0,t)\right)D^2v(0,y,t)$\\
        $-3a^2\bar{u}_{xx}(0,t)D v(0,y,t)-\Div D^2p(0,y,t)$.
    \end{enumerate}
\end{lemma}


\begin{proof}
    A direct calculation gives (1) and (2). Taking the divergence of \eqref{reformulated_problem2}$_2$, we find that $\omega$ satisfies the elliptic equation
    \begin{equation}
        \label{temp4_01}
        -\Delta \omega+\omega-v=0.
    \end{equation}
    From \eqref{temp4_01} we obtain the recurrence relation
    \begin{equation}
        \label{temp4_02}
        \begin{aligned}[b]
            D^2\omega=&a^2\omega_{xx}+2ab\omega_{xy}+b^2\omega_{yy}\\
            =&a^2(\omega-v-\omega_{yy})+2ab\omega_{xy}+b^2\omega_{yy}\\
            =&2b\partial_yD\omega +B\omega-a^2v.
        \end{aligned}
    \end{equation}
    Setting $x=0$ and using (1) and (2) in \eqref{temp4_02} gives (3). Successive differentiation of \eqref{temp4_02} with the operator $D$ yields (4) and (5). From (1), (2), $\eqref{reformulated_problem2}_1$ and \eqref{smooth_ib_condition1}, we obtain
    \begin{equation}\label{temp4_03}
        u_-Dv(0,y,t)=-\Div p(0,y,t).
    \end{equation}
    Applying $D$ to $\eqref{reformulated_problem2}_1$ gives
    \begin{equation}
        \label{temp4_04}
        Dv_t+(Dv)^2+(v+\bar{u})D^2v+2a\bar{u}_xDv+a^2\bar{u}_{xx}v+\Div Dp=0.
    \end{equation}
    Evaluating \eqref{temp4_04} at $x=0$ gives (7). Applying $D$ to \eqref{temp4_04} yields
    \begin{equation}
        \label{temp4_05}
        D^2v_t+(v+\bar{u})D^3v+3DvD^2v+3a\bar{u}_{x}D^2v+3a^2\bar{u}_{xx}Dv+a^3\bar{u}_{xxx}v+\Div D^2p=0.
    \end{equation}
    Evaluating \eqref{temp4_05} at $x=0$ gives (8).
\end{proof}

We next establish regularity estimates for the elliptic equation.
\begin{lemma}\label{elliptic_regularity1}
    Given a function $v(x,y,t)$ satisfying $v(0,y,t)=0$, suppose that $p(x,y,t)$ solves the elliptic problem
    \begin{equation}
        \label{special_elliptic_problem}
        \begin{cases}
            -\nabla \Div p+p+\nabla v=0,\\
            ap_1(0,y,t)+bp_2(0,y,t)=0.
        \end{cases}
    \end{equation}
    Then for any $0\le t\le T $ and any integer $s\ge 0$, the following estimates hold:
    \begin{enumerate}
        \item If $v\in L^\infty(0,T;H^s)$, then
        $$
            \norm{p}^2_{H^{s+1}}\le C\norm{v}^2_{H^s}.
        $$
        \item If $\nabla v\in L^2(0,T;H^s)$, then
        $$
            \int_{0}^{t}\norm{p}^2_{H^{s+2}}\d\tau\le C\int_{0}^{t}\norm{\nabla v}^2_{H^s}\d\tau.
        $$
        \item If $\partial_tv\in L^\infty(0,T;H^s)$, then
        $$
            \norm{\partial_t p}^2_{H^{s+1}}\le C\norm{\partial_tv}^2_{H^s}.
        $$
        \item If $\partial_t v\in L^2(0,T;H^s)$, then
        $$
            \int_{0}^{t}\norm{\partial_tp}^2_{H^{s+1}}\d\tau\le C\int_{0}^{t}\norm{\partial_t v}^2_{H^s}\d\tau.
        $$
    \end{enumerate}

\end{lemma}
\begin{proof}
    We first prove (1). As before, let $\omega=v-\Div p$. Then $\omega$ satisfies $p=-\nabla\omega $ and the elliptic equation
    \begin{equation}
        \label{temp4_06}
        \begin{cases}
            -\Delta \omega+\omega-v=0,\\
            D\omega(0,y,t)=0.
        \end{cases}
    \end{equation}
    For $s=0$, squaring \eqref{temp4_06} and integrating over $\Rp$ gives
    \begin{equation}
        \label{temp4_07}
        \begin{aligned}
            [b]
            \norm{v}^2=&\norm{\Delta \omega }^2+\norm{\omega}^2+2\norm{\nabla \omega}^2-2\int_{\Rp}\Div(\omega\nabla\omega)\d x\d y\\
            =&\norm{\nabla^2\omega}^2+\norm{\omega}^2+2\norm{\nabla \omega}^2+2\int_{\Rp}\left(\omega_{xx}\omega_{yy}-\omega_{xy}^2-\Div(\omega\nabla\omega)\right)\d x\d y.
        \end{aligned}
    \end{equation}
    Since $D\omega(0,y,t)=0$, we can estimate the last term in \eqref{temp4_07} as follows
    \begin{equation}
        \label{temp4_08}
        \begin{aligned}
            [b]
            &2\int_{\Rp}\left(\omega_{xx}\omega_{yy}-\omega_{xy}^2-\Div(\omega\nabla\omega)\right)\d x\d y\\
            =&2\int_{\Rp}\left(\partial_x(\omega_{x}\omega_{yy})-\partial_y(\omega_x\omega_{xy})-\Div(\omega\nabla\omega)\right)\d x\d y\\
            =&-2\int_{\mathbb{R}}\left(\omega_x(0,y,t)\omega_{yy}(0,y,t)-\omega(0,y,t)\omega_x(0,y,t)\right)\d y\\
            =&\frac{2b}{a}\int_{\mathbb{R}}\left(\omega_y(0,y,t)\omega_{yy}(0,y,t)-\omega(0,y,t)\omega_y(0,y,t)\right)\d y=0.
        \end{aligned}
    \end{equation}
    Combining \eqref{temp4_07} and \eqref{temp4_08} gives
    \begin{equation}
        \label{s0}
        \norm{p}^2_{H^1}\le  \norm{\omega}^2_{H^2}\le C\norm{v}^2.
    \end{equation}
    Now suppose that (1) holds for some $s=k\ge0$. We show that it also holds for $s=k+1$. Consider the elliptic problem satisfied by $p_y$
    \begin{equation}
        \label{elliptic_equation1}
        \begin{cases}
            -\nabla \Div p_y+p_y+\nabla v_y=0,\\
            ap_{1y}(0,y,t)+bp_{2y}(0,y,t)=0.
        \end{cases}
    \end{equation}
    Since $v\in L^\infty(0,T;H^{k+1})$, we have $v_y\in L^\infty(0,T;H^{k})$. By the induction hypothesis, (1) holds for $s=k$, so $p_y\in L^\infty(0,T;H^{k+1})$. From $\partial^{k+1}_x\eqref{temp4_06}$ and $\partial^{k}_x\partial_y\eqref{temp4_06}$ we obtain
    \begin{equation*}
        \norm{\partial_x^{k+2}p}^2=\norm{\partial_x^{k+3}\omega}^2+ \norm{\partial_x^{k+2}\partial_y\omega}^2 \le C \left(\norm{\nabla^{k+1}p_y}^2+\norm{\nabla^k p}^2+\norm{\nabla^{k+1} v}^2\right).
    \end{equation*}
    Hence $p\in L^\infty(0,T;H^{k+2})$.

    We next prove (2). As in \eqref{temp3_50}, we rewrite the elliptic equation \eqref{special_elliptic_problem} as
    \begin{equation}
        \label{temp4_09}
        -\Delta p+p+\nabla v=0.
    \end{equation}
    Equation \eqref{temp4_09} gives the two elliptic problems
    \begin{equation}
        \label{elliptic_problem2}
        \begin{cases}
            -\Delta D\omega+D\omega-Dv=0,\\
            D\omega(0,y,t)=0,
        \end{cases}
    \end{equation}
    and
    \begin{equation}
        \label{elliptic_problem3}
        \begin{cases}
            -\Delta p_2+p_2+ v_y=0,\\
            Dp_2(0,y,t)=ap_{1y}(0,y,t)+bp_{2y}(0,y,t)=0.
        \end{cases}
    \end{equation}
    As in \eqref{temp4_07}, squaring \eqref{elliptic_problem2} and integrating over $\Rp$, we obtain
    \begin{equation}
        \label{temp4_010}
        \begin{aligned}
            [b]
            \norm{ Dv}^2=&\norm{\nabla^2D\omega}^2+\norm{D\omega}^2+2\norm{\nabla D\omega}^2\\
            &+2\int_{\Rp}\left(D\omega_{xx}D\omega_{yy}-(D\omega_{xy})^2-\Div(D\omega\nabla D\omega)\right)\d x\d y.
        \end{aligned}
    \end{equation}
    Since $D\omega(0,y,t)=0$, we can estimate the last term in \eqref{temp4_010} as follows
    \begin{equation}
        \label{temp4_011}
        \begin{aligned}
            [b]
            &2\int_{\Rp}\left(D\omega_{xx}D\omega_{yy}-(D\omega_{xy})^2-\Div(D\omega\nabla D\omega)\right)\d x\d y\\
            =&2\int_{\Rp}\left(\partial_x(D\omega_{x}D\omega_{yy})-\partial_y(D\omega_{x}D\omega_{xy})-\Div(D\omega\nabla D\omega)\right)\d x\d y\\
            =&-2\int_{\mathbb{R}}\left(D\omega_{x}(0,y,t)D\omega_{yy}(0,y,t)-D\omega(0,y,t)D\omega_{x}(0,y,t)\right)\d y=0.
        \end{aligned}
    \end{equation}
    The elliptic problem for $p_2$ has the same form as that for $\omega$. Thus the calculations leading to \eqref{temp4_07} and \eqref{temp4_08} give
    \begin{equation}
        \label{temp4_012}
        \int_{0}^{t}\norm{p_2}_{H^2}^2\d\tau\le C\int_{0}^{t}\norm{v_y}^2\d\tau.
    \end{equation}
    Combining \eqref{temp4_010}, \eqref{temp4_011} and \eqref{temp4_012} yields
    \begin{equation*}
        \int_{0}^{t}\norm{p}^2_{H^2}\d\tau\le C\int_0^t\left(\norm{D\omega}^2_{H^2}+\norm{p_2}^2_{H^2}\right)\d\tau\le C\int_{0}^{t}\norm{\nabla v}^2\d\tau.
    \end{equation*}
    The result now follows by induction as in the proof of (1). The proofs of (3) and (4) are also similar to that of (1), so we omit the details.
\end{proof}

\begin{lemma}\label{2lemma_energy1}
    Under the assumptions of Lemma \ref{a_priori2}, let $T>0$ be arbitrary and suppose that $(v,p)$ solves the initial-boundary value problem \eqref{reformulated_problem2}, \eqref{reformulated_ib_data1} on $[0,T]$. Then for any $t\in[0,T]$, we have
    \begin{equation}
        \label{2energy1}
        \norm{v}^2 +  \int_{0}^{t} \left( \norm{\sqrt{\bar{u}_x}v}^2 +  \norm{\Div p}^2 + \norm{p}^2 \right) d\tau \le C.
    \end{equation}
\end{lemma}
\begin{proof}
    The proof is similar to that of Lemma \ref{lemma_energy1}, except that the boundary conditions affect the estimates in \eqref{temp3_0} and \eqref{temp3_3}. By property (2) of Lemma \ref{boundary_estimate}, we have
    \begin{equation*}
        \begin{aligned}
            [b]
            \int_{\Rp}\Div\left(p(v-\Div p)\right)\d x \d y=&\int_{\mathbb{R}}\omega_x(0,y,t)\omega(0,y,t)\d y\\
            =&-\frac{b}{a}\int_{\mathbb{R}}\omega_y(0,y,t)\omega(0,y,t)\d y=0.
        \end{aligned}
    \end{equation*}
    Since $v(0,y,t)=0$, the additional boundary term in \eqref{temp3_3} vanishes. This proves \eqref{2energy1}.
\end{proof}

\begin{lemma}\label{2lemma_energy2}
    Under the assumptions of Lemma \ref{a_priori2}, let $T>0$ be arbitrary and suppose that $(v,p)$ solves the initial-boundary value problem \eqref{reformulated_problem2}, \eqref{reformulated_ib_data1} on $[0,T]$. Then for any $t\in[0,T]$, we have
    \begin{equation}
        \label{2energy2}
        \begin{aligned}
            [b]
            &\norm{\nabla v}^2 +\int_0^t \left(  \norm{\nabla v}^2 +\norm{\nabla  p}^2_{H^1}\right)\d\tau \le C.
        \end{aligned}
    \end{equation}
\end{lemma}
\begin{proof}
    As in Lemma \ref{lemma_energy2}, we estimate the energies of $Dv$ and $v_y$ separately. We begin with the energy of $Dv$. The boundary conditions affect the estimates in \eqref{temp3_6} and \eqref{temp3_7}. Recalculating the term in \eqref{temp3_6}, we obtain
    \begin{equation}
        \label{temp4_1}
        \begin{aligned}[b]
            &\int_{\Rp}\Div\left(DpDv-Dp\Div Dp\right)\d x\d y=\int_{\mathbb{R}}D\omega_x(0,y,t)D\omega(0,y,t)\d y=0.
        \end{aligned}
    \end{equation}
    The estimate in \eqref{temp3_7} now becomes
    \begin{equation}
        \label{temp4_2}
        \begin{aligned}[b]
            &\int_{\Rp}\left( (Dv+a\bar{u}_x)|Dv|^2 + (v+\bar{u}) D^2 v Dv + a\bar{u}_x |Dv|^2 \right)\d x\d y\\
            \ge& a \norm{\sqrt{\bar{u}_x} Dv}^2-\frac{1}{2}au_-\int_{\mathbb{R}} |Dv(0,y,t)|^2\d y.
        \end{aligned}
    \end{equation}
    By property (6) of Lemma \ref{boundary_estimate} and the Gagliardo--Nirenberg inequality, we estimate the last term in \eqref{temp4_2} as follows
    \begin{equation}
        \label{2temp4_3}
        \begin{aligned}
            [b]
            \left|\frac{1}{2}au_-\int_{\mathbb{R}} |Dv(0,y,t)|^2\d y\right|\le& C\int_{\mathbb{R}} |\Div p(0,y,t)|^2\d y\\
            \le& C\int_{\mathbb{R}} \norm{\Div p(\cdot,y,t)}_{L^2(\mathbb{R}_+)}\norm{\Div p_x(\cdot,y,t)}_{L^2(\mathbb{R}_+)}\d y\\
            \le & \varepsilon\left(\norm{\Div D p}^2+\norm{\Div p_y}^2\right)+C\norm{\Div p}^2.
        \end{aligned}
    \end{equation}
    Combining \eqref{temp4_1}--\eqref{2temp4_3} with \eqref{temp3_5}, \eqref{temp3_9}, \eqref{temp3_11} and \eqref{2energy1} gives
    \begin{equation}
        \label{temp4_4}
        \begin{aligned}
            [b]
            &\norm{Dv}^2 + \int_{0}^{t}\left(\norm{Dv}^2+ \norm{\Div Dp}^2 + \norm{Dp}^2 \right)\d\tau\\
            \le& C+C\varepsilon\int_{0}^{t}\left(\norm{\Div D p}^2+\norm{\Div p_y}^2\right)\d \tau.
        \end{aligned}
    \end{equation}

    We next estimate the energy of $v_y$. The boundary conditions affect the estimates in \eqref{temp3_001} and \eqref{temp3_13}. By property (2) of Lemma \ref{boundary_estimate}, the estimate in \eqref{temp3_001} becomes
    \begin{equation*}
        \begin{aligned}
            \int_{\Rp} \Div\left( p_yv_y-p_y\Div p_y\right) \d x\d y =&\int_{\mathbb{R}}\omega_{xy}(0,y,t)\omega_y(0,y,t)\d y\\
            =&-\frac{b}{a}\int_{\mathbb{R}}\omega_{yy}(0,y,t)\omega_y(0,y,t)\d y=0.
        \end{aligned}
    \end{equation*}
    The boundary condition $v_y(0,y,t)=0$ makes the additional boundary term in \eqref{temp3_13} vanish. We thus obtain the following energy estimate for $v_y$
    \begin{equation}
        \label{temp4_5}
        \norm{v_y}^2 + \int_{0}^{t} \left( \norm{v_y}^2+\norm{\Div p_y}^2 + \norm{p_y}^2 \right) \d \tau\le C.
    \end{equation}
    Combining Lemma \ref{elliptic_regularity1} with \eqref{temp4_4} and \eqref{temp4_5} and choosing $\varepsilon$ sufficiently small, we obtain \eqref{2energy2}.
\end{proof}

\begin{lemma}\label{2lemma_energy3}
    Under the assumptions of Lemma \ref{a_priori2}, let $T>0$ be arbitrary and suppose that $(v,p)$ solves the initial-boundary value problem \eqref{reformulated_problem2}, \eqref{reformulated_ib_data1} on $[0,T]$. Then for any $t\in[0,T]$, we have
    \begin{equation}
        \label{2energy3}
        \begin{aligned}
            [b]
            &\norm{\nabla^2 v}^2+ \int_{0}^{t} \left( \norm{\nabla^2 v}^2+\norm{\nabla ^2p}^2_{H^1} \right)\d \tau \le C.
        \end{aligned}
    \end{equation}
\end{lemma}
\begin{proof}
    As in Lemma \ref{lemma_energy3}, we estimate the energies of $D^2v$, $Dv_y$ and $v_{yy}$ separately. We begin with the energy of $D^2v$. The boundary conditions affect the estimates in \eqref{temp3_17} and \eqref{temp3_18}. From \eqref{temp3_17} and properties (1), (3), (4) and (6) of Lemma \ref{boundary_estimate}, we obtain
    \begin{equation}
        \label{temp4_6}
        \begin{aligned}[b]
            &\int_{\Rp}\Div\left(D^2pD^2v-D^2p\Div D^2p\right)\d x\d y\\
            =&\int_{\mathbb{R}}\left(\frac{1}{a}D^3\omega(0,y,t)-\frac{b}{a}D^2\omega_y(0,y,t)\right)D^2\omega(0,y,t)\d y\\
            =&-\frac{1}{a}\int_{\mathbb{R}}\left(-bB\Div p_y(0,y,t)-a^2Dv(0,y,t)\right)B\Div p(0,y,t)\d y\\
            =&-\frac{a}{u_-}\int_{\mathbb{R}}\Div p(0,y,t)B\Div p(0,y,t)\d y\\
            =&-\frac{a^3}{u_-}\int_{\mathbb{R}}|\Div p(0,y,t)|^2\d y-\frac{a^3+ab^2}{u_-}\int_{\mathbb{R}}|\Div p_y(0,y,t)|^2\d y\\
            =&-\frac{a^3}{u_-}\int_{\mathbb{R}}|\Div p(0,y,t)|^2\d y-\frac{a^3+ab^2}{u_-}\int_{\mathbb{R}}| p_2(0,y,t)|^2\d y.
        \end{aligned}
    \end{equation}
    The Gagliardo--Nirenberg inequality gives the following estimate for the last two terms in \eqref{temp4_6}
    \begin{equation}
        \label{temp4_7}
        \begin{aligned}
            [b]
            &\left|\frac{a^3}{u_-}\int_{\mathbb{R}}\left|\Div p(0,y,t)\right|^2\d y\right|+\left|\frac{a^3+ab^2}{u_-}\int_{\mathbb{R}}\left|p_2(0,y,t)\right|^2\d y\right|\le C\norm{ p}^2_{H^2}.
        \end{aligned}
    \end{equation}
    Arguing as in \eqref{temp3_18}, we obtain
    \begin{equation}
        \label{temp4_8}
        \begin{aligned}[b]
            &\int_{\Rp}\left( 3(Dv+a\bar{u}_x)|D^2 v|^2 + (v+\bar{u}) D^3 v D^2 v \right)\d x\d y\\
            =& \frac{5}{2}\int_{\Rp}(Dv+a\bar{u}_x)|D^2 v|^2 \d x\d y-\frac{1}{2}au_-\int_{\mathbb{R}}|D^2v(0,y,t)|^2\d y.
        \end{aligned}
    \end{equation}
    Using properties (1), (6) and (7) of Lemma \ref{boundary_estimate}, the Gagliardo--Nirenberg inequality, and \eqref{v_xy_boundedness2}, we estimate the last term in \eqref{temp4_8} as follows
    \begin{equation}
        \label{temp4_9}
        \begin{aligned}
            [b]
            &\left|\frac{1}{2}au_-\int_{\mathbb{R}} |D^2v(0,y,t)|^2\d y\right|\\
            \le& C\int_{\mathbb{R}} \left(|Dv_t(0,y,t)|^2+|Dv(0,y,t)|^4+|Dv(0,y,t)|^2+|\Div Dp(0,y,t)|^2\right)\d y\\
            \le& C(1+\sup_{y\in \mathbb{R}}|Dv(0,y,t)|^2)\int_{\mathbb{R}} \left(|\omega_t(0,y,t)|^2+|\Div p(0,y,t)|^2\right)\d y\\
            \le & C\left(\norm{v_t}^2+\norm{\Div p}_{H^1}^2\right),
        \end{aligned}
    \end{equation}
    where in the last step we have argued as in \eqref{temp4_07}, \eqref{temp4_08} and \eqref{s0} to obtain $\norm{\omega_t}^2_{H^2}\le C\norm{v_t}^2$. From $\eqref{reformulated_problem2}_1$, \eqref{2energy1}, \eqref{2energy2}, \eqref{v_boundedness2} and Lemma \ref{smooth_approximation_properties2}, we obtain
    \begin{equation}
        \label{temp4_001}
        \begin{aligned}
            [b]
           \int_{0}^{t}\norm{v_t}^2\d\tau
            \le& C\int_{0}^{t}\left(\norm{\nabla v}^2+\norm{\sqrt{\bar{u}_x}v}^2+\norm{\Div p}^2\right)\d\tau
            \le C.
        \end{aligned}
    \end{equation}
    Combining \eqref{temp4_6}--\eqref{temp4_001}, \eqref{temp3_16}, \eqref{temp3_19}, \eqref{temp3_20}, \eqref{2energy1} and \eqref{2energy2} gives
    \begin{equation}
        \label{D2v_energy2}
        \begin{aligned}
            [b]
            &\norm{D^2 v}^2 + \int_0^t\left(\norm{D^2 v}^2 + \norm{\Div D^2 p}^2 + \norm{D^2 p}^2\right)\d \tau \le C.
        \end{aligned}
    \end{equation}

    We next estimate the energy of $Dv_y$. The boundary conditions affect the estimates in \eqref{temp3_002} and \eqref{temp3_22}. Arguing as in \eqref{temp4_1} and using \eqref{temp3_23} and property (2) of Lemma \ref{boundary_estimate}, we replace the estimate in \eqref{temp3_002} by
    \begin{equation}\label{temp4_10}
        \begin{aligned}[b]
            \int_{\Rp}\Div\left(Dp_yDv_y-Dp_y\Div Dp_y\right)\d x\d y=&\int_{\mathbb{R}}D\omega_{xy}(0,y,t)D\omega_y(0,y,t)\d y=0.
        \end{aligned}
    \end{equation}
    The estimate in \eqref{temp3_22} now becomes
    \begin{equation}
        \label{temp4_11}
        \begin{aligned}[b]
            &\int_{\Rp}\left( 2(Dv+a\bar{u}_x)|Dv_y|^2 +(v+\bar{u})D^2 v_yDv_y \right)\d x\d y\\
            =&\frac{3}{2}\int_{\Rp}(Dv+a\bar{u}_x)|Dv_y|^2\d x\d y -\frac{1}{2}au_-\int_{\mathbb{R}}|Dv_y(0,y,t)|^2\d y.
        \end{aligned}
    \end{equation}
    Properties (1) and (6) of Lemma \ref{boundary_estimate} and the Gagliardo--Nirenberg inequality give the following estimate for the last term in \eqref{temp4_11}
    \begin{equation}
        \label{temp4_12}
        \left|\frac{1}{2}au_-\int_{\mathbb{R}}|Dv_y(0,y,t)|^2\d y\right|\le C\int_{\mathbb{R}}| p_2(0,y,t)|^2\d y\le C\norm{ p}_{H^1}^2.
    \end{equation}
    Combining \eqref{temp4_10}--\eqref{temp4_12}, \eqref{temp3_21}, \eqref{temp3_23}, \eqref{temp3_24}, \eqref{D2v_energy2}, \eqref{2energy1} and \eqref{2energy2} gives
    \begin{equation}
        \label{Dvy_energy2}
        \begin{aligned}
            [b]
            &\norm{Dv_y}^2 + \int_{0}^{t} \left( \norm{Dv_y}^2+\norm{\Div Dp_y}^2 + \norm{Dp_y}^2 \right) \d \tau\le  C.
        \end{aligned}
    \end{equation}

    We next estimate the energy of $v_{yy}$. The boundary conditions affect the estimates in \eqref{temp3_003} and \eqref{temp3_26}. By property (2) of Lemma \ref{boundary_estimate}, the estimate in \eqref{temp3_003} becomes
    \begin{equation*}
        \begin{aligned}
            \int_{\Rp} \Div\left( p_{yy}v_{yy}-p_{yy}\Div p_{yy}\right) \d x\d y =&-\frac{b}{a}\int_{\mathbb{R}}\omega_{yyy}(0,y,t)\omega_{yy}(0,y,t)\d y=0.
        \end{aligned}
    \end{equation*}
    The boundary condition $v_{yy}(0,y,t)=0$ makes the additional boundary term in \eqref{temp3_26} vanish. We thus obtain the following energy estimate for $v_{yy}$
    \begin{equation}
        \label{vyy_energy2}
        \norm{v_{yy}}^2 + \int_{0}^{t} \left( \norm{v_{yy}}^2+\norm{\Div p_{yy}}^2 + \norm{p_{yy}}^2 \right) \d \tau\le C.
    \end{equation}
    Combining Lemma \ref{elliptic_regularity1} with \eqref{D2v_energy2}, \eqref{Dvy_energy2} and \eqref{vyy_energy2} yields \eqref{2energy3}.
\end{proof}

\begin{lemma}\label{2lemma_energy4}
    Under the assumptions of Lemma \ref{a_priori2}, let $T>0$ be arbitrary and suppose that $(v,p)$ solves the initial-boundary value problem \eqref{reformulated_problem2}, \eqref{reformulated_ib_data1} on $[0,T]$. Then for any $t\in[0,T]$, we have
    \begin{equation}
        \label{2energy4}
        \norm{\nabla^3 v}^2 + \int_{0}^{t} \left( \norm{\nabla^3 v}^2+ \norm{\nabla^3 p}^2_{H^1}  \right)\d \tau \le C.
    \end{equation}
\end{lemma}
\begin{proof}
    As in Lemma \ref{lemma_energy4}, we estimate the energies of $D^3v$, $D^2v_y$, $Dv_{yy}$ and $v_{yyy}$ separately. We begin with the energy of $D^3v$. The boundary conditions affect the estimates in \eqref{temp3_30}, \eqref{temp3_31} and \eqref{temp3_32}. From \eqref{temp3_30} and properties (3), (4), (5) and (6) of Lemma \ref{boundary_estimate}, we obtain
    \begin{equation}
        \label{temp4_18}
        \begin{aligned}[b]
            &\int_{\Rp}\Div\left(D^3pD^3v-D^3p\Div D^3p\right)\d x\d y\\
            =&\int_{\mathbb{R}}\left(\frac{1}{a}D^4\omega(0,y,t)-\frac{b}{a}D^3\omega_y(0,y,t)\right)D^3\omega(0,y,t)\d y\\
            =&\frac{1}{a}\int_{\mathbb{R}}\left(2bD^3\omega_y(0,y,t)-B^2\Div p(0,y,t)-a^2D^2 v(0,y,t)\right)D^3\omega(0,y,t)\d y\\
            =&\frac{1}{a}\int_{\mathbb{R}}\left(-B^2\Div p(0,y,t)-a^2D^2 v(0,y,t)\right)\left(-2bB\Div p_y(0,y,t)-a^2Dv(0,y,t)\right)\d y\\
            =&\int_{\mathbb{R}}\Big(-\frac{a}{u_-}|B\Div p(0,y,t)|^2+2abD^2v(0,y,t)B\Div p_y(0,y,t)\\
            &+a^3D^2v(0,y,t)Dv(0,y,t)\Big)\d y\\
            =&\int_{\mathbb{R}}\Big(-\frac{a}{u_-}|D^2\omega (0,y,t)|^2-2abD^2v(0,y,t)D^2\omega_y(0,y,t)+a^3D^2v(0,y,t)Dv(0,y,t)\Big)\d y.
        \end{aligned}
    \end{equation}
    From \eqref{temp4_9} and \eqref{temp4_18}, we obtain
    \begin{equation}
        \label{temp4_19}
        \begin{aligned}
            [b]
            &\left|\int_{\Rp}\Div\left(D^3pD^3v-D^3p\Div D^3p\right)\d x\d y\right|\\
            \le & C\int_{\mathbb{R}}\left(|D^2 \omega(0,y,t)|^2+|D^2 \omega_y(0,y,t)|^2+|D^2v(0,y,t)|^2+|Dv(0,y,t)|^2\right)\d y\\
            \le& C\left(\norm{v_t}^2+\norm{\nabla p}_{H^2}^2+\norm{\nabla v}^2_{H^1}\right).
        \end{aligned}
    \end{equation}
    The estimate in \eqref{temp3_31} now becomes
    \begin{equation}
        \label{temp4_21}
        \begin{aligned}[b]
            &\int_{\Rp}\left( 4(Dv+a\bar{u}_x)|D^3 v|^2 + (v+\bar{u}) D^4 v D^3 v \right)\d x\d y\\
            =& \frac{7}{2}\int_{\Rp}(Dv+a\bar{u}_x)|D^3 v|^2 \d x\d y-\frac{1}{2}au_-\int_{\mathbb{R}}|D^3v(0,y,t)|^2\d y.
        \end{aligned}
    \end{equation}
    Using \eqref{temp4_9}, the Gagliardo--Nirenberg inequality, \eqref{v_xy_boundedness2}, Lemma \ref{smooth_approximation_properties2} and properties (6), (7) and (8) of Lemma \ref{boundary_estimate}, we estimate the last term in \eqref{temp4_21} as follows
    \begin{equation}
        \label{temp4_22}
        \begin{aligned}
            [b]
            &\left|\frac{1}{2}au_-\int_{\mathbb{R}} |D^3v(0,y,t)|^2\d y\right|\\
            \le& C\int_{\mathbb{R}} \left(|D^2v_t(0,y,t)|^2+|D^2v(0,y,t)|^2+|Dv(0,y,t)|^2+|\Div D^2p(0,y,t)|^2\right)\d y\\
            \le& C\int_{\mathbb{R}} \Big(|\omega_{tt}(0,y,t)|^2+|\omega_t(0,y,t)|^2+|D^2v(0,y,t)|^2+|Dv(0,y,t)|^2+| Dp(0,y,t)|^2\Big)\d y\\
            \le & C\left(\norm{v_{tt}}^2+\norm{ v_t}^2+\norm{\nabla v}_{H^1}^2+\norm{\nabla p}_{H^1}^2\right),
        \end{aligned}
    \end{equation}
    where in the last step we have argued as in \eqref{temp4_07}--\eqref{s0} to obtain $\norm{\omega_{tt}}^2_{H^2}\le C\norm{v_{tt}}^2$. To estimate $v_{tt}$, we use $\partial_t\eqref{reformulated_problem2}_1$, $\nabla\eqref{reformulated_problem2}_1$, \eqref{temp4_001}, \eqref{v_boundedness2}, \eqref{v_xy_boundedness2} and Lemma \ref{smooth_approximation_properties2} to obtain
    \begin{equation}
        \label{temp4_23_0}
        \begin{aligned}
            [b]
            &\int_{0}^{t}\norm{v_{tt}}^2\d\tau\\
            \le &C \int_{0}^{t}\left(\norm{v_t}^2_{H^1}+\norm{\nabla v}^2+\norm{\bar{u}_{xt}}^2_{L^\infty}\norm{v}^2+\norm{\Div p_t}^2\right)\d\tau\\
            \le& C\int_{0}^{t}\left(\norm{v_t}^2+\norm{\nabla v}^2_{H^1}+(\norm{\bar{u}_{xt}}^2_{H^1}+\norm{\bar{u}_{xx}}^2_{H^1})\norm{v}^2+\norm{\Div p_t}^2+\norm{\nabla \Div p}^2\right)\d\tau
            \le C.
        \end{aligned}
    \end{equation}
    In the last step we used $\norm{\Div p_t}^2\le C\norm{v_t}^2$.

    Before estimating the term in \eqref{temp3_32}, we first consider $D^2v(0,y,t)$. Arguing as in \eqref{temp4_9}, we use properties (1), (6) and (7) of Lemma \ref{boundary_estimate}, Lemma \ref{elliptic_regularity1}, the Gagliardo--Nirenberg inequality, and \eqref{v_boundedness2}, \eqref{v_xy_boundedness2}, \eqref{reformulated_problem2}$_1$, \eqref{2energy1}, \eqref{2energy2} and \eqref{2energy3} to obtain
    \begin{equation}
        \label{temp4_23}
        \begin{aligned}
            [b]
            \sup_{y\in\mathbb{R},t\ge 0}|D^2v(0,y,t)|
            \le& C\sup_{y\in\mathbb{R},t\ge 0}\left(|\omega_t(0,y,t)|+|\Div p(0,y,t)|\right)\\
            \le&C\sup_{t\ge0}\left(\norm{\omega_t}_{H^2}+\norm{p}_{H^3}\right)\le C\sup_{t\ge0}\left(\norm{v_t}+\norm{v}_{H^2}\right)\\
            \le& C\sup_{t\ge 0}\norm{v}_{H^2}\le C.
        \end{aligned}
    \end{equation}
    Using \eqref{temp4_9} and \eqref{temp4_23}, we replace the estimate in \eqref{temp3_32} by
    \begin{equation}
        \label{temp4_24}
        \begin{aligned}[b]
            \left|3\int_{\Rp}|D^2v|^2D^3v\d x\d y\right|\le a\int_{\mathbb{R}}|D^2v(0,y,t)|^3\d y
            \le& C\int_{\mathbb{R}}|D^2v(0,y,t)|^2\d y
            \\
            \le& C\left(\norm{v_t}^2+\norm{\Div p}_{H^1}^2\right).
        \end{aligned}
    \end{equation}
    Combining \eqref{temp4_001}, \eqref{temp4_18}--\eqref{temp4_24}, \eqref{temp3_29}, \eqref{temp3_34}, \eqref{2energy1}, \eqref{2energy2} and \eqref{2energy3} gives
    \begin{equation}
       \label{D3v_energy2}
        \norm{D^3 v}^2 + \int_0^t\left(\norm{D^3v}^2+ \norm{\Div D^3 p}^2 + \norm{D^3 p}^2\right)\d \tau \le C.
    \end{equation}

    We next estimate the energy of $D^2v_y$. The boundary conditions affect the estimates in \eqref{temp3_004}, \eqref{temp3_36} and \eqref{temp3_39}. Arguing as in \eqref{temp4_6} and using properties (1), (3), (4) and (6) of Lemma \ref{boundary_estimate}, we replace the estimate in \eqref{temp3_004} by
    \begin{equation}\label{temp4_25}
        \begin{aligned}[b]
            &\left|\int_{\Rp}\Div\left(D^2p_yD^2v_y-D^2p_y\Div D^2p_y\right)\d x\d y\right|\\
            =&\left|-\frac{a^3}{u_-}\int_{\mathbb{R}}|\Div p_y(0,y,t)|^2\d y-\frac{a^3+ab^2}{u_-}\int_{\mathbb{R}}| p_{2y}(0,y,t)|^2\d y\right|\\
            \le&C\norm{\nabla p}^2_{H^2}.
        \end{aligned}
    \end{equation}
    The estimate in \eqref{temp3_36} now becomes
    \begin{equation}
        \label{temp4_26}
        \begin{aligned}[b]
            &\int_{\Rp}\left( 3(Dv+a\bar{u}_x)|D^2v_y|^2 +(v+\bar{u})D^3 v_yD^2v_y \right)\d x\d y\\
            =&\frac{5}{2}\int_{\Rp}(Dv+a\bar{u}_x)|D^2v_y|^2\d x\d y -\frac{1}{2}au_-\int_{\mathbb{R}}|D^2v_y(0,y,t)|^2\d y.
        \end{aligned}
    \end{equation}
    Using properties (1), (6) and (7) of Lemma \ref{boundary_estimate}, Lemma \ref{smooth_approximation_properties2}, \eqref{v_xy_boundedness2} and the Gagliardo--Nirenberg inequality, we estimate the last term in \eqref{temp4_26} as follows
    \begin{equation}
        \label{temp4_27}
        \begin{aligned}
            [b]
            &\left|\frac{1}{2}au_-\int_{\mathbb{R}}|D^2v_y(0,y,t)|^2\d y\right|\\
             \le& C\int_{\mathbb{R}} \left(|Dv_{yt}(0,y,t)|^2+|Dv_y(0,y,t)|^2+|\Div Dp_y(0,y,t)|^2\right)\d y\\
            \le& C\int_{\mathbb{R}} \left(|\omega_{yt}(0,y,t)|^2+|\Div p_y(0,y,t)|^2\right)\d y\\
            \le & C\left(\norm{v_{t}}^2+\norm{\Div p_y}_{H^1}^2\right).
        \end{aligned}
    \end{equation}
    Using the Gagliardo--Nirenberg inequality, \eqref{temp4_23} and property (6) of Lemma \ref{boundary_estimate}, we replace the estimate in \eqref{temp3_39} by
    \begin{equation}
        \label{temp4_28}
        \begin{aligned}[b]
            &\left|\int_{\Rp}3 D^2 v D v_y D^2 v_y\d x\d y\right|\\
            \le &\varepsilon\left(\norm{ D^2v_y}^2+\norm{Dv_{yy}}^2\right)+C\varepsilon^{-1}\norm{D^3v}^2+\frac{3a}{2}\int_{\mathbb{R}}|D^2v(0,y,t)||Dv_y(0,y,t)|^2\d y\\
            \le &\varepsilon\left(\norm{ D^2v_y}^2+\norm{Dv_{yy}}^2\right)+C\left(\varepsilon^{-1}\norm{D^3v}^2+\norm{\Div p_y}^2_{H^1}\right).
        \end{aligned}
    \end{equation}
    Combining \eqref{temp4_001}, \eqref{temp4_25}--\eqref{temp4_28}, \eqref{temp3_35}, \eqref{temp3_40}, \eqref{D3v_energy2}, \eqref{2energy1}, \eqref{2energy2} and \eqref{2energy3} gives
    \begin{equation}
        \label{D2vy_energy2}
        \begin{aligned}
            [b]
            &\norm{D ^2v_y}^2 + \int_0^t\left(\norm{D^2 v_y}^2 + \norm{\Div D^2 p_y}^2 + \norm{D^2 p_y}^2\right)\d \tau \\
            \le& C+C\varepsilon\int_{0}^{t}\left(\norm{ D^2v_y}^2+\norm{Dv_{yy}}^2\right)\d\tau.
        \end{aligned}
    \end{equation}

    We next estimate the energy of $Dv_{yy}$. The boundary conditions affect the estimates in \eqref{temp3_005}, \eqref{temp3_42} and \eqref{temp3_44}. Arguing as in \eqref{temp4_1}, we replace the estimate in \eqref{temp3_005} by
    \begin{equation}\label{temp4_29}
        \begin{aligned}[b]
            &\int_{\Rp}\Div\left(Dp_{yy}Dv_{yy}-Dp_{yy}\Div Dp_{yy}\right)\d x\d y=0.
        \end{aligned}
    \end{equation}
    The estimate in \eqref{temp3_42} now becomes
    \begin{equation}
        \label{temp4_30}
        \begin{aligned}[b]
            &\int_{\Rp}\left( 2(Dv+a\bar{u}_x)|Dv_{yy}|^2 +(v+\bar{u})D^2 v_{yy}Dv_{yy} \right)\d x\d y\\
            =&\frac{3}{2}\int_{\Rp}(Dv+a\bar{u}_x)|Dv_{yy}|^2\d x\d y -\frac{1}{2}au_-\int_{\mathbb{R}}|Dv_{yy}(0,y,t)|^2\d y.
        \end{aligned}
    \end{equation}
    Properties (1) and (6) of Lemma \ref{boundary_estimate} and the Gagliardo--Nirenberg inequality give the following estimate for the last term in \eqref{temp4_30}
    \begin{equation}
        \label{temp4_31}
        \left|\frac{1}{2}au_-\int_{\mathbb{R}}|Dv_{yy}(0,y,t)|^2\d y\right|\le C\int_{\mathbb{R}}|\omega_{yy}(0,y,t)|^2\d y\le C\norm{\nabla p}_{H^1}^2.
    \end{equation}
    The boundary condition $v_{yy}(0,y,t)=0$ makes the additional boundary term in \eqref{temp3_44} vanish. Combining \eqref{temp4_001}, \eqref{temp4_29}--\eqref{temp4_31}, \eqref{temp3_41}, \eqref{temp3_44}, \eqref{temp3_45}, \eqref{D3v_energy2}, \eqref{D2vy_energy2}, \eqref{2energy1}, \eqref{2energy2} and \eqref{2energy3} gives
    \begin{equation}
        \label{Dvyy_energy2}
         \begin{aligned}
            [b]
            &\norm{ Dv_{yy}}^2 + \int_0^t\left(\norm{D v_{yy}}^2 + \norm{\Div D p_{yy}}^2 + \norm{D p_{yy}}^2\right)\d \tau \\
            \le& C+C\varepsilon\int_{0}^{t}\left(\norm{ D^2v_y}^2+\norm{Dv_{yy}}^2+\norm{ v_{yyy}}^2\right)\d\tau.
        \end{aligned}
    \end{equation}

    We next estimate the energy of $v_{yyy}$. The boundary conditions affect the estimates in \eqref{temp3_0005}, \eqref{temp3_47} and \eqref{temp3_48}. By property (2) of Lemma \ref{boundary_estimate}, the estimate in \eqref{temp3_0005} becomes
    \begin{equation*}
        \begin{aligned}
            \int_{\Rp} \Div\left( p_{yyy}v_{yyy}-p_{yyy}\Div p_{yyy}\right) \d x\d y =&-\frac{b}{a}\int_{\mathbb{R}}\omega_{yyyy}(0,y,t)\omega_{yyy}(0,y,t)\d y=0.
        \end{aligned}
    \end{equation*}
    The boundary conditions $v_{yyy}(0,y,t)=v_{yy}(0,y,t)=0$ make the additional boundary terms in \eqref{temp3_47} and \eqref{temp3_48} vanish. We thus obtain the following energy estimate for $v_{yyy}$
    \begin{equation}
        \label{vyyy_energy2}
        \begin{aligned}
            [b]
            &\norm{v_{yyy}}^2 + \int_{0}^{t} \left( \norm{v_{yyy}}^2+\norm{\Div p_{yyy}}^2 + \norm{p_{yyy}}^2 \right) \d \tau\\
            \le& C+C\varepsilon\int_{0}^{t}\left(\norm{ D^2v_y}^2+\norm{Dv_{yy}}^2+\norm{ v_{yyy}}^2\right)\d\tau.
        \end{aligned}
    \end{equation}
    Combining Lemma \ref{elliptic_regularity1} with \eqref{D3v_energy2}, \eqref{D2vy_energy2}, \eqref{Dvyy_energy2} and \eqref{vyyy_energy2} gives \eqref{2energy4}.

\end{proof}

\begin{lemma}\label{2lemma_energy5}
    Under the assumptions of Lemma \ref{a_priori2}, let $T>0$ be arbitrary and suppose that $(v,p)$ solves the initial-boundary value problem \eqref{reformulated_problem2}, \eqref{reformulated_ib_data1} on $[0,T]$. Then for any $t\in[0,T]$, we have
    \begin{equation}
        \label{2energy5}
        \begin{aligned}
            [b]
            &\norm{v_t}_{H^2}^2 + \norm{p}_{H^4}^2+\norm{p_t}_{H^3}^2  +\int_{0}^{t}\left( \norm{v_t}_{H^2}^2+ \norm{ p_t}_{H^3}^2  \right)\d \tau \le C.
        \end{aligned}
    \end{equation}
\end{lemma}

\begin{proof}
    The lemma follows from Lemma \ref{elliptic_regularity1} and \eqref{2energy1}, \eqref{2energy2}, \eqref{2energy3}, \eqref{2energy4} and \eqref{temp3_52}.
\end{proof}

Combining Lemmas \ref{2lemma_energy1}, \ref{2lemma_energy2}, \ref{2lemma_energy3}, \ref{2lemma_energy4} and \ref{2lemma_energy5} proves Lemma \ref{a_priori2} for the first type of boundary conditions.

\subsection{A Priori Estimates for the Second Type of Boundary Conditions}
For the second type of boundary conditions, the {\it a priori} estimates again follow the same general argument as for the Cauchy problem. The additional difficulty lies in estimating the boundary terms. In most proofs, we therefore omit the steps common to both problems and focus on the differences.
The following lemma provides the estimates we need at the boundary.
\begin{lemma}
    \label{boundary_estimate2}
    Under the assumptions of Lemma \ref{a_priori2}, let $T>0$ be arbitrary and suppose that $(v,p)$ solves the initial-boundary value problem \eqref{reformulated_problem2}, \eqref{reformulated_ib_data2} on $[0,T]$. Then the following identities hold for all $y\in\mathbb{R}$ and $t\in[0,T]$:
    \begin{enumerate}
        \item $p_2(0,y,t)=0$, $p_{1x}(0,y,t)=0$.
        \item $u_-Dv(0,y,t)=0$.
        \item If $u_->0$, then $u_-D^2v(0,y,t)=-ap_1(0,y,t)$.
        \item If $u_->0$, then $u_-D^3v(0,y,t)=\frac{a}{u_-}\left(p_{1t}+p_1+3a\bar{u}_{x}p_1\right)(0,y,t)-2abp_{1y}(0,y,t)$.
    \end{enumerate}
\end{lemma}
\begin{proof}
    The boundary conditions $v(0,y,t)=\Div p (0,y,t)=0$, together with $\eqref{reformulated_problem2}_1$ and \eqref{smooth_ib_condition2}, give
    \begin{equation}\label{2temp4_03}
        u_-Dv(0,y,t)=0.
    \end{equation}
    Applying $D$ to $\eqref{reformulated_problem2}_1$ gives
    \begin{equation}
        \label{2temp4_04}
        Dv_t+(Dv)^2+(v+\bar{u})D^2v+2a\bar{u}_xDv+a^2\bar{u}_{xx}v+\Div Dp=0.
    \end{equation}
    Evaluating \eqref{2temp4_04} and \eqref{temp3_8} at $x=0$ and using (1) and (2), we obtain (3). Applying $D$ to \eqref{2temp4_04} yields
    \begin{equation}
        \label{2temp4_05}
        D^2v_t+(v+\bar{u})D^3v+3DvD^2v+3a\bar{u}_{x}D^2v+3a^2\bar{u}_{xx}Dv+a^3\bar{u}_{xxx}v+\Div D^2p=0.
    \end{equation}
    Evaluating \eqref{2temp4_05} at $x=0$ and using (1) and (3), we have (4).
\end{proof}

We next establish regularity estimates for the elliptic equation.
\begin{lemma}\label{elliptic_regularity2}
    Given a function $v(x,y,t)$ satisfying $v(0,y,t)=0$, suppose that $p(x,y,t)$ solves the elliptic problem
    \begin{equation}
        \label{special_elliptic_problem2}
        \begin{cases}
            -\nabla \Div p+p+\nabla v=0,\\
            \Div p(0,y,t)=0.
        \end{cases}
    \end{equation}
    Then for any $0\le t\le T $ and any integer $s\ge 0$, the following estimates hold:
    \begin{enumerate}
        \item If $v\in L^\infty(0,T;H^s)$, then
        $$
            \norm{p}^2_{H^{s+1}}\le C\norm{v}^2_{H^s}.
        $$
        \item If $\nabla v\in L^2(0,T;H^s)$, then
        $$
            \int_{0}^{t}\norm{p}^2_{H^{s+2}}\d\tau\le C\int_{0}^{t}\norm{\nabla v}^2_{H^s}\d\tau.
        $$
        \item If $\partial_tv\in L^\infty(0,T;H^s)$, then
        $$
            \norm{\partial_t p}^2_{H^{s+1}}\le C\norm{\partial_tv}^2_{H^s}.
        $$
        \item If $\partial_t v\in L^2(0,T;H^s)$, then
        $$
            \int_{0}^{t}\norm{\partial_tp}^2_{H^{s+1}}\d\tau\le C\int_{0}^{t}\norm{\partial_t v}^2_{H^s}\d\tau.
        $$
    \end{enumerate}

\end{lemma}
\begin{proof}
    We first prove (1). By $\Curl p=0$ and property (1) of Lemma \ref{boundary_estimate2}, the components $p_1$ and $p_2$ satisfy the respective elliptic problems
    \begin{equation}
        \label{2temp4_06}
        \begin{cases}
            -\Delta p_1+p_1+ v_x=0,\\
           p_{1x}(0,y,t)=0,
        \end{cases}
    \end{equation}
    and
    \begin{equation}
        \label{22temp4_06}
        \begin{cases}
            -\Delta p_2+p_2+ v_y=0,\\
           p_{2}(0,y,t)=0.
        \end{cases}
    \end{equation}
    For $s=0$, multiplying \eqref{2temp4_06} by $p_1$ and integrating over $\Rp$ gives
    \begin{equation}
        \label{2temp4_07}
        \begin{aligned}
            [b]
            \norm{p_1}^2_{H^1}+\int_{\Rp}\left((p_1v-p_1p_{1x})_x-(p_1 p_{1y})_y\right)\d x\d y=\int_{\Rp}v p_{1x}\d x\d y\le \frac{1}{2}\norm{\nabla p_1}^2+C\norm{v}^2.
        \end{aligned}
    \end{equation}
    The boundary conditions $v(0,y,t)=p_{1x}(0,y,t)=0$ make the second term in \eqref{2temp4_07} vanish. Hence
    \begin{equation}
        \label{2s0}
        \norm{p_1}^2_{H^1}\le C\norm{v}^2\le C.
    \end{equation}
    Estimating \eqref{22temp4_06} as in \eqref{2temp4_07} and \eqref{2s0} gives
    \begin{equation}
        \label{22s0}
        \norm{p_2}^2_{H^1}\le C\norm{v}^2\le C.
    \end{equation}
    The result then follows by induction as in Lemma \ref{elliptic_regularity1}. The proof of (2) is similar to that of part (2) of Lemma \ref{elliptic_regularity1}, with a different treatment of the boundary terms. The proofs of (3) and (4) are similar to that of (1). We therefore omit the details.
\end{proof}

\begin{lemma}\label{3lemma_energy1}
    Under the assumptions of Lemma \ref{a_priori2}, let $T>0$ be arbitrary and suppose that $(v,p)$ solves the initial-boundary value problem \eqref{reformulated_problem2}, \eqref{reformulated_ib_data2} on $[0,T]$. Then for any $t\in[0,T]$, we have
    \begin{equation}
        \label{3energy1}
        \norm{v}^2 +  \int_{0}^{t} \left( \norm{\sqrt{\bar{u}_x}v}^2 +  \norm{\Div p}^2 + \norm{p}^2 \right) d\tau \le C.
    \end{equation}
\end{lemma}
\begin{proof}
    We prove as in Lemma \ref{lemma_energy1}. Since $v(0,y,t)=\Div p(0,y,t)=0$, the additional boundary terms in \eqref{temp3_0} and \eqref{temp3_3} vanish. This proves \eqref{3energy1}.
\end{proof}

\begin{lemma}\label{3lemma_energy2}
    Under the assumptions of Lemma \ref{a_priori2}, let $T>0$ be arbitrary and suppose that $(v,p)$ solves the initial-boundary value problem \eqref{reformulated_problem2}, \eqref{reformulated_ib_data2} on $[0,T]$. Then for any $t\in[0,T]$, we have
    \begin{equation}
        \label{3energy2}
        \begin{aligned}
            [b]
            &\norm{\nabla v}^2 +\int_0^t \left(  \norm{\nabla v}^2 +\norm{\nabla  p}^2_{H^1}\right)\d\tau \le C.
        \end{aligned}
    \end{equation}
\end{lemma}
\begin{proof}
    As in Lemma \ref{lemma_energy2}, we estimate the energies of $Dv$ and $v_y$ separately. We begin with the energy of $Dv$. The boundary conditions affect the estimates in \eqref{temp3_6} and \eqref{temp3_7}. By property (1) of Lemma \ref{boundary_estimate2}, the estimate in \eqref{temp3_6} becomes
    \begin{equation}
        \label{2temp4_1}
        \begin{aligned}[b]
            \int_{\Rp}\Div\left(DpDv-Dp\Div Dp\right)\d x\d y&=\int_{\mathbb{R}}Dp_1(0,y,t)\left(ap_1(0,y,t)+bp_2(0,y,t)\right)\d y\\
            &=ab\int_{\mathbb{R}}p_{1y}(0,y,t)p_1(0,y,t)\d y=0.
        \end{aligned}
    \end{equation}
    By property (2) of Lemma \ref{boundary_estimate2}, the additional boundary term in \eqref{temp3_7} vanishes. Combining \eqref{2temp4_1}, \eqref{temp3_5}, \eqref{temp3_6}, \eqref{temp3_9}, \eqref{temp3_11} and \eqref{3energy1} gives
    \begin{equation}
        \label{2temp4_4}
        \begin{aligned}
            [b]
            &\norm{Dv}^2 + \int_{0}^{t}\left(\norm{Dv}^2+ \norm{\Div Dp}^2 + \norm{Dp}^2 \right)\d\tau\\
            \le& C+C\varepsilon\int_{0}^{t}\left(\norm{\Div D p}^2+\norm{\Div p_y}^2\right)\d \tau.
        \end{aligned}
    \end{equation}

    We next estimate the energy of $v_y$. The boundary conditions affect the estimates in \eqref{temp3_001} and \eqref{temp3_13}.
    The boundary conditions $v_y(0,y,t)=\Div p_y(0,y,t)=0$ make the additional boundary terms in \eqref{temp3_001} and \eqref{temp3_13} vanish. We thus obtain the following energy estimate for $v_y$
    \begin{equation}
        \label{2temp4_5}
        \norm{v_y}^2 + \int_{0}^{t} \left( \norm{v_y}^2+\norm{\Div p_y}^2 + \norm{p_y}^2 \right) \d \tau\le C.
    \end{equation}
    Combining Lemma \ref{elliptic_regularity2} with \eqref{2temp4_4} and \eqref{2temp4_5}, and choosing $\varepsilon$ sufficiently small, we obtain \eqref{3energy2}.
\end{proof}

\begin{lemma}\label{3lemma_energy3}
    Under the assumptions of Lemma \ref{a_priori2}, let $T>0$ be arbitrary and suppose that $(v,p)$ solves the initial-boundary value problem \eqref{reformulated_problem2}, \eqref{reformulated_ib_data2} on $[0,T]$. Then for any $t\in[0,T]$, we have
    \begin{equation}
        \label{3energy3}
        \begin{aligned}
            [b]
            &\norm{\nabla^2 v}^2+ \int_{0}^{t} \left( \norm{\nabla^2 v}^2+\norm{\nabla ^2p}^2_{H^1} \right)\d \tau \le C.
        \end{aligned}
    \end{equation}
\end{lemma}
\begin{proof}
    As in Lemma \ref{lemma_energy3}, we estimate the energies of $D^2v$, $Dv_y$ and $v_{yy}$ separately. We begin with the energy of $D^2v$. The boundary conditions affect the estimates in \eqref{temp3_17} and \eqref{temp3_18}. By the Gagliardo--Nirenberg inequality, the estimate in \eqref{temp3_17} becomes
    \begin{equation}
        \label{2temp4_6}
        \begin{aligned}[b]
            &\left|\int_{\Rp}\Div\left(D^2pD^2v-D^2p\Div D^2p\right)\d x\d y\right|\\
            =&\left|\int_{\mathbb{R}}D^2p_1(0,y,t)\left(aDp_1(0,y,t)+bDp_2(0,y,t)\right)\d y\right|\\
            \le& \varepsilon\norm{\nabla^3 p}^2+C\norm{\nabla p}_{H^1}^2.
        \end{aligned}
    \end{equation}
    Arguing as in \eqref{temp3_18}, we obtain
    \begin{equation}
        \label{2temp4_8}
        \begin{aligned}[b]
            &\int_{\Rp}\left( 3(Dv+a\bar{u}_x)|D^2 v|^2 + (v+\bar{u}) D^3 v D^2 v \right)\d x\d y\\
            =& \frac{5}{2}\int_{\Rp}(Dv+a\bar{u}_x)|D^2 v|^2 \d x\d y-\frac{1}{2}au_-\int_{\mathbb{R}}|D^2v(0,y,t)|^2\d y.
        \end{aligned}
    \end{equation}
    When $u_-=0$, the last term in \eqref{2temp4_8} vanishes. When $u_->0$, property (3) of Lemma \ref{boundary_estimate2} and the Gagliardo--Nirenberg inequality give the following estimate for the last term in \eqref{2temp4_8}
    \begin{equation}
        \label{2temp4_9}
        \begin{aligned}
            [b]
            &\left|\frac{1}{2}au_-\int_{\mathbb{R}} |D^2v(0,y,t)|^2\d y\right|\le C\int_{\mathbb{R}}|p_1(0,y,t)|^2\d y\le C\norm{p}^2_{H^1}.
        \end{aligned}
    \end{equation}
    Combining \eqref{2temp4_6}--\eqref{2temp4_9}, \eqref{temp3_16}, \eqref{temp3_19}, \eqref{temp3_20}, \eqref{3energy1} and \eqref{3energy2} gives
    \begin{equation}
        \label{2D2v_energy2}
        \begin{aligned}
            [b]
            &\norm{D^2 v}^2 + \int_0^t\left(\norm{D^2 v}^2 + \norm{\Div D^2 p}^2 + \norm{D^2 p}^2\right)\d \tau \le C+C\varepsilon\int_{0}^{t}\norm{\nabla^3 p}^2\d\tau.
        \end{aligned}
    \end{equation}

    We next estimate the energy of $Dv_y$. The boundary conditions affect the estimates in \eqref{temp3_002} and \eqref{temp3_22}. Arguing as in \eqref{2temp4_1} and using property (1) of Lemma \ref{boundary_estimate2}, we replace the estimate in \eqref{temp3_002} by
    \begin{equation}\label{2temp4_10}
        \begin{aligned}[b]
            \int_{\Rp}\Div\left(Dp_yDv_y-Dp_y\Div Dp_y\right)\d x\d y=ab\int_{\mathbb{R}}p_{1yy}(0,y,t)p_{1y}(0,y,t)\d y=0.
        \end{aligned}
    \end{equation}
    When $u_-=0$, the additional boundary term in \eqref{temp3_22} vanishes. When $u_->0$, property (2) of Lemma \ref{boundary_estimate2} gives $Dv_y(0,y,t)=0$, so the boundary term again vanishes. Combining \eqref{2temp4_10}, \eqref{temp3_21}, \eqref{temp3_22}, \eqref{temp3_23}, \eqref{temp3_24}, \eqref{2D2v_energy2}, \eqref{3energy1} and \eqref{3energy2} gives
    \begin{equation}
        \label{2Dvy_energy2}
        \begin{aligned}
            [b]
            &\norm{Dv_y}^2 + \int_{0}^{t} \left( \norm{Dv_y}^2+\norm{\Div Dp_y}^2 + \norm{Dp_y}^2 \right) \d \tau\le  C+C\varepsilon\int_{0}^{t}\norm{\nabla^3 p}^2\d\tau.
        \end{aligned}
    \end{equation}

    We next estimate the energy of $v_{yy}$. The boundary conditions $v_{yy}(0,y,t)=\Div p_{yy}(0,y,t)=0$ make the additional boundary terms in \eqref{temp3_003} and \eqref{temp3_26} vanish. Combining \eqref{temp3_25}--\eqref{temp3_28}, \eqref{2Dvy_energy2} and \eqref{3energy2} gives
    \begin{equation}
        \label{2vyy_energy2}
        \norm{v_{yy}}^2 + \int_{0}^{t} \left( \norm{v_{yy}}^2+\norm{\Div p_{yy}}^2 + \norm{p_{yy}}^2 \right) \d \tau\le C+C\varepsilon\int_{0}^{t}\norm{\nabla^3 p}^2\d\tau.
    \end{equation}
    Combining Lemma \ref{elliptic_regularity2} with \eqref{2D2v_energy2}, \eqref{2Dvy_energy2} and \eqref{2vyy_energy2}, and choosing $\varepsilon$ sufficiently small, we obtain \eqref{3energy3}.
\end{proof}

Before deriving the third-order energy estimates, we address the boundary terms that arise when $u_-=0$. These terms are difficult to control because some of the conclusions of Lemma \ref{boundary_estimate2} no longer hold when $u_-=0$.
\begin{lemma}\label{3lemma_boundary}
    Under the assumptions of Lemma \ref{a_priori2}, let $T>0$ be arbitrary and suppose that $(v,p)$ solves the initial-boundary value problem \eqref{reformulated_problem2}, \eqref{reformulated_ib_data2} on $[0,T]$. If $u_-=0$, then for any $t\in[0,T]$, we have
    \begin{equation}
        \label{3boundary}
        \int_{0}^{t}\int_{\mathbb{R}} \left( |D^2v(0,y,\tau)|^3+|D^2v(0,y,\tau)||Dv_y(0,y,\tau)|^2  \right)\d y  \d \tau \le C.
    \end{equation}
\end{lemma}
\begin{proof}
    The boundary condition $v(0,y,t)=0$ gives $Dv_y(0,y,t)=av_{xy}(0,y,t)$. Differentiating \eqref{reformulated_problem2}$_1$ with respect to $x$, adding the first component of \eqref{reformulated_problem2}$_2$ and letting $x=0$, we obtain
    \begin{equation}
        \label{0temp4_1}
        v_{xt}(0,y,t)+(1+Dv(0,y,t)+2a\bar{u}_x(0,t))v_{x}(0,y,t)=-p_1(0,y,t).
    \end{equation}
    Differentiating \eqref{0temp4_1} with respect to $y$ gives
    \begin{equation}
        \label{0temp4_2}
        v_{xyt}(0,y,t)+(1+2(Dv(0,y,t)+a\bar{u}_x(0,t)))v_{xy}(0,y,t)=-p_{1y}(0,y,t).
    \end{equation}
    Adding \eqref{D2v}$_1$ and \eqref{temp3_19} and letting $x=0$, we have
    \begin{equation}
        \label{0temp4_3}
        \begin{aligned}
            [b]
            &D^2v_{t}(0,y,t)+(1+3(Dv(0,y,t)+a\bar{u}_x(0,t)))D^2v(0,y,t)\\
            =&-2abp_{1y}(0,y,t)-3a^3\bar{u}_{xx}(0,t)v_{x}(0,y,t).
        \end{aligned}
    \end{equation}
    Multiplying \eqref{0temp4_2} by $|v_{xy}(0,y,t)|v_{xy}(0,y,t)$ and \eqref{0temp4_3} by $|D^2v(0,y,t)|D^2v(0,y,t)$, adding and integrating over $\mathbb{R}$, we obtain
    \begin{equation}
        \label{0temp4_4}
        \begin{aligned}
            [b]
            &\dt\left(\norm{v_{xy}(0,\cdot,t)}^3_{L^3(\mathbb{R})}+\norm{D^2v(0,\cdot,t)}^3_{L^3(\mathbb{R})}\right)+\norm{v_{xy}(0,\cdot,t)}^3_{L^3(\mathbb{R})}+\norm{D^2v(0,\cdot,t)}^3_{L^3(\mathbb{R})}\\
            \le& C\int_{\mathbb{R}}\left(|p_{1y}(0,y,t)||v_{xy}(0,y,t)|^2+(|p_{1y}(0,y,t)|+|v_x(0,y,t)|)|D^2v(0,y,t)|^2\right)\d y\\
            \le &\frac{1}{2}\left(\norm{v_{xy}(0,\cdot,t)}^3_{L^3(\mathbb{R})}+\norm{D^2v(0,\cdot,t)}^3_{L^3(\mathbb{R})}\right)+C\int_{\mathbb{R}}\left(|p_{1y}(0,y,t)|^3+|v_{x}(0,y,t)|^3\right)\d y.
        \end{aligned}
    \end{equation}
    Here we have used \eqref{monotonicity2} and Lemma \ref{smooth_approximation_properties2}. Using Lemma \ref{elliptic_regularity2},  \eqref{v_xy_boundedness2}, \eqref{3energy1}, \eqref{3energy2} and \eqref{3energy3}, we estimate the last term in \eqref{0temp4_4} as follows
    \begin{equation}
        \label{0temp4_5}
        \begin{aligned}
            [b]
            &\int_{\mathbb{R}}\left(|p_{1y}(0,y,t)|^3+|v_{x}(0,y,t)|^3\right)\d y\\
            \le&C\norm{\nabla p}_{H^2}\int_{\mathbb{R}}|p_{1y}(0,y,t)|^2\d y+\norm{v_x}_{L^\infty}\int_{\mathbb{R}}|v_{x}(0,y,t)|^2\d y\\
            \le &C\norm{v}_{H^2}\norm{\nabla p}_{H^1}^2+C\norm{\nabla v}_{H^1}^2\\
            \le& C\left(\norm{\nabla p}^2_{H^1}+\norm{\nabla v}^2_{H^1}\right).
        \end{aligned}
    \end{equation}
    Combining \eqref{0temp4_4}, \eqref{0temp4_5}, \eqref{3energy2} and \eqref{3energy3} gives
    \begin{equation}
        \label{0temp4_6}
        \begin{aligned}
            [b]
            &\norm{v_{xy}(0,\cdot,t)}^3_{L^3(\mathbb{R})}+\norm{D^2v(0,\cdot,t)}^3_{L^3(\mathbb{R})}\\
            &+\int_{0}^{t}\left(\norm{v_{xy}(0,\cdot,\tau)}^3_{L^3(\mathbb{R})}+\norm{D^2v(0,\cdot,\tau)}^3_{L^3(\mathbb{R})}\right)\d\tau\le C.
        \end{aligned}
    \end{equation}
    Young's inequality and \eqref{0temp4_6} yield \eqref{3boundary}.
\end{proof}

\begin{lemma}\label{3lemma_energy4}
    Under the assumptions of Lemma \ref{a_priori2}, let $T>0$ be arbitrary and suppose that $(v,p)$ solves the initial-boundary value problem \eqref{reformulated_problem2}, \eqref{reformulated_ib_data2} on $[0,T]$. Then for any $t\in[0,T]$, we have
    \begin{equation}
        \label{3energy4}
        \norm{\nabla^3 v}^2 + \int_{0}^{t} \left( \norm{\nabla^3 v}^2+ \norm{\nabla^3 p}^2_{H^1}  \right)\d \tau \le C.
    \end{equation}
\end{lemma}
\begin{proof}
    As in Lemma \ref{lemma_energy4}, we estimate the energies of $D^3v$, $D^2v_y$, $Dv_{yy}$ and $v_{yyy}$, respectively. We begin with the energy of $D^3v$. The boundary conditions affect the estimates in \eqref{temp3_30}, \eqref{temp3_31} and \eqref{temp3_32}. From \eqref{temp3_30} and the Gagliardo--Nirenberg inequality, we obtain
    \begin{equation}
        \label{2temp4_18}
        \begin{aligned}[b]
            &\left|\int_{\Rp}\Div\left(D^3pD^3v-D^3p\Div D^3p\right)\d x\d y\right|\\
            =&\left|\int_{\mathbb{R}}D^3p_1(0,y,t)\left(aD^2p_1(0,y,t)+bD^2p_2(0,y,t)\right)\d y\right|\\
            \le&\varepsilon\norm{\nabla^4p}^2+C\norm{\nabla^2p}^2_{H^1}.
        \end{aligned}
    \end{equation}
    The estimate in \eqref{temp3_31} now becomes
    \begin{equation}
        \label{2temp4_21}
        \begin{aligned}[b]
            &\int_{\Rp}\left( 4(Dv+a\bar{u}_x)|D^3 v|^2 + (v+\bar{u}) D^4 v D^3 v \right)\d x\d y\\
            =& \frac{7}{2}\int_{\Rp}(Dv+a\bar{u}_x)|D^3 v|^2 \d x\d y-\frac{1}{2}au_-\int_{\mathbb{R}}|D^3v(0,y,t)|^2\d y.
        \end{aligned}
    \end{equation}
    When $u_-=0$, the last term in \eqref{2temp4_21} vanishes. When $u_->0$, Lemmas \ref{smooth_approximation_properties2} and \ref{elliptic_regularity2} and property (4) of Lemma \ref{boundary_estimate2} give the following estimate for the last term in \eqref{2temp4_21}
    \begin{equation}
        \label{2temp4_22}
        \begin{aligned}
            [b]
            &\left|\frac{1}{2}au_-\int_{\mathbb{R}} |D^3v(0,y,t)|^2\d y\right|\\
            \le& C\int_{\mathbb{R}} \left(|p_{1t}(0,y,t)|^2+|p_1(0,y,t)|^2+|p_{1y}(0,y,t)|^2\right)\d y\\
            \le& C\left(\norm{v_t}^2+\norm{p}^2_{H^2}\right).
        \end{aligned}
    \end{equation}
    As in \eqref{temp4_001}, we have
    \begin{equation}
        \label{22temp4_22}
        \begin{aligned}
            [b]
           \int_{0}^{t}\norm{v_t}^2\d\tau
            \le& C\int_{0}^{t}\left(\norm{\nabla v}^2+\norm{\sqrt{\bar{u}_x}v}^2+\norm{\Div p}^2\right)\d\tau
            \le C.
        \end{aligned}
    \end{equation}
    The estimate in \eqref{temp3_32} now becomes
    \begin{equation}
        \label{2temp4_24}
        \begin{aligned}[b]
            \left|3\int_{\Rp}|D^2v|^2D^3v\d x\d y\right|\le a\int_{\mathbb{R}}|D^2v(0,y,t)|^3\d y.
        \end{aligned}
    \end{equation}
    When $u_-=0$, Lemma \ref{3lemma_boundary} provides a bound for \eqref{2temp4_24}. When $u_->0$, we use property (3) of Lemma \ref{boundary_estimate2}, Lemma \ref{elliptic_regularity2} and \eqref{3energy1}, \eqref{3energy2} and \eqref{3energy3} to estimate the last term in \eqref{2temp4_24} as follows
    \begin{equation}
        \label{22temp4_24}
        \begin{aligned}
            [b]
            a\int_{\mathbb{R}}|D^2v(0,y,t)|^3\d y\le & C\norm{p_1}_{L^\infty}\int_{\mathbb{R}}|p_1(0,y,t)|^2\d y
            \le C\norm{v}_{H^1}\norm{p}^2_{H^1}\le C\norm{p}^2_{H^1}.
        \end{aligned}
    \end{equation}
    Combining Lemma \ref{3lemma_boundary}, \eqref{2temp4_18}--\eqref{22temp4_24}, \eqref{temp3_29}, \eqref{temp3_34}, \eqref{3energy1}, \eqref{3energy2} and \eqref{3energy3} gives
    \begin{equation}
       \label{2D3v_energy2}
        \norm{D^3 v}^2 + \int_0^t\left(\norm{D^3v}^2+ \norm{\Div D^3 p}^2 + \norm{D^3 p}^2\right)\d \tau \le C+C\varepsilon\int_{0}^{t}\norm{\nabla^4p}^2\d \tau.
    \end{equation}

    We next estimate the energy of $D^2v_y$. The boundary conditions affect the estimates in \eqref{temp3_004}, \eqref{temp3_36} and \eqref{temp3_39}. Using the Gagliardo--Nirenberg inequality, we replace the estimate in \eqref{temp3_004} by
    \begin{equation}\label{2temp4_25}
        \begin{aligned}[b]
            &\left|\int_{\Rp}\Div\left(D^2p_yD^2v_y-D^2p_y\Div D^2p_y\right)\d x\d y\right|\\
            =&\left|\int_{\mathbb{R}}D^2p_{1y}(0,y,t)\left(aDp_{1y}(0,y,t)+bDp_{2y}(0,y,t)\right)\d y\right|\\
            \le& \varepsilon\norm{\nabla^4 p}^2+C\varepsilon^{-1}\norm{\nabla^2 p}_{H^1}^2.
        \end{aligned}
    \end{equation}
    The estimate in \eqref{temp3_36} now becomes
    \begin{equation}
        \label{2temp4_26}
        \begin{aligned}[b]
            &\int_{\Rp}\left( 3(Dv+a\bar{u}_x)|D^2v_y|^2 +(v+\bar{u})D^3 v_yD^2v_y \right)\d x\d y\\
            =&\frac{5}{2}\int_{\Rp}(Dv+a\bar{u}_x)|D^2v_y|^2\d x\d y -\frac{1}{2}au_-\int_{\mathbb{R}}|D^2v_y(0,y,t)|^2\d y.
        \end{aligned}
    \end{equation}
    When $u_-=0$, the last term in \eqref{2temp4_26} vanishes. When $u_->0$, property (3) of Lemma \ref{boundary_estimate2} and the Gagliardo--Nirenberg inequality give the following estimate for the last term in \eqref{2temp4_26}
    \begin{equation}
        \label{2temp4_27}
        \begin{aligned}
            [b]
            \frac{1}{2}au_-\int_{\mathbb{R}}|D^2v_y(0,y,t)|^2\d y\le C\int_{\mathbb{R}}|p_{1y}(0,y,t)|^2\d y\le C\norm{\nabla p}^2_{H^1}.
        \end{aligned}
    \end{equation}
    The estimate in \eqref{temp3_39} now becomes
    \begin{equation}
        \label{2temp4_28}
        \begin{aligned}[b]
            &\left|\int_{\Rp}3 D^2 v D v_y D^2 v_y\d x\d y\right|\\
            \le &C \norm{D^3v}\left(\norm{D^2v_y}+\norm{Dv_{yy}}\right)+\frac{3a}{2}\int_{\mathbb{R}}|D^2v(0,y,t)||Dv_y(0,y,t)|^2\d y\\
            \le&\varepsilon^{\frac{1}{2}}\norm{\nabla^3v}^2+C\varepsilon^{-\frac{1}{2}}\norm{D^3v}^2+\frac{3a}{2}\int_{\mathbb{R}}|D^2v(0,y,t)||Dv_y(0,y,t)|^2\d y.
        \end{aligned}
    \end{equation}
    When $u_-=0$, Lemma \ref{3lemma_boundary} controls the last term in \eqref{2temp4_28}. When $u_->0$, property (2) of Lemma \ref{boundary_estimate2} gives $Dv_y(0,y,t)=0$, so the last term in \eqref{2temp4_28} vanishes. Combining Lemma \ref{3lemma_boundary}, \eqref{2temp4_25}--\eqref{2temp4_28}, \eqref{temp3_35}, \eqref{temp3_40}, \eqref{2D3v_energy2}, \eqref{3energy1}, \eqref{3energy2} and \eqref{3energy3} gives
    \begin{equation}
        \label{2D2vy_energy2}
        \begin{aligned}
            [b]
            &\norm{D ^2v_y}^2 + \int_0^t\left(\norm{D^2 v_y}^2 + \norm{\Div D^2 p_y}^2 + \norm{D^2 p_y}^2\right)\d \tau \\
            \le& C+C\varepsilon^{\frac{1}{2}}\int_{0}^{t}\left(\norm{ \nabla^3v}^2+\norm{\nabla^4p}^2\right)\d\tau.
        \end{aligned}
    \end{equation}

    We next estimate the energy of $Dv_{yy}$. The boundary conditions affect the estimates in \eqref{temp3_005}, \eqref{temp3_42} and \eqref{temp3_44}. Arguing as in \eqref{2temp4_1}, we replace the estimate in \eqref{temp3_005} by
    \begin{equation}\label{2temp4_29}
        \begin{aligned}[b]
            &\int_{\Rp}\Div\left(Dp_{yy}Dv_{yy}-Dp_{yy}\Div Dp_{yy}\right)\d x\d y=ab\int_{\mathbb{R}}p_{1yyy}(0,y,t)p_{1yy}(0,y,t)\d y=0.
        \end{aligned}
    \end{equation}
    The estimate in \eqref{temp3_42} now becomes
    \begin{equation}
        \label{2temp4_30}
        \begin{aligned}[b]
            &\int_{\Rp}\left( 2(Dv+a\bar{u}_x)|Dv_{yy}|^2 +(v+\bar{u})D^2 v_{yy}Dv_{yy} \right)\d x\d y\\
            =&\frac{3}{2}\int_{\Rp}(Dv+a\bar{u}_x)|Dv_{yy}|^2\d x\d y -\frac{1}{2}au_-\int_{\mathbb{R}}|Dv_{yy}(0,y,t)|^2\d y.
        \end{aligned}
    \end{equation}
    When $u_-=0$, the last term in \eqref{2temp4_30} vanishes. When $u_->0$, property (2) of Lemma \ref{boundary_estimate2} implies that this term again vanishes. The boundary condition $v_{yy}(0,y,t)=0$ makes the additional boundary term in \eqref{temp3_44} vanish. However, the change in the energy estimate for $D^3v$ requires us to adjust the coefficients in \eqref{temp3_44} as follows
    \begin{equation}
        \label{2temp4_31}
        \begin{aligned}[b]
            &\left|\int_{\Rp}\left(2 |D v_y|^2 D v_{yy} + v_{yy} D^2 v D v_{yy}\right)\d x\d y\right|\\
            \le& \varepsilon^{\frac{1}{2}}\left(\norm{Dv_{yy}}^2+\norm{v_{yyy}}^2\right)+C\varepsilon^{-\frac{1}{2}}\norm{D^3v}^2.
        \end{aligned}
    \end{equation}
    Combining \eqref{2temp4_29}--\eqref{2temp4_31}, \eqref{temp3_41}, \eqref{temp3_44}, \eqref{temp3_45}, \eqref{2D3v_energy2}, \eqref{2D2vy_energy2}, \eqref{3energy1}, \eqref{3energy2} and \eqref{3energy3} gives
    \begin{equation}
        \label{2Dvyy_energy2}
         \begin{aligned}
            [b]
            &\norm{ Dv_{yy}}^2 + \int_0^t\left(\norm{D v_{yy}}^2 + \norm{\Div D p_{yy}}^2 + \norm{D p_{yy}}^2\right)\d \tau \\
            \le& C+C\varepsilon^{\frac{1}{2}}\int_{0}^{t}\left(\norm{ \nabla^3v}^2+\norm{\nabla^4p}^2\right)\d\tau.
        \end{aligned}
    \end{equation}

    We next estimate the energy of $v_{yyy}$. In view of the boundary conditions $v_{yyy}(0,y,t)=\Div p_{yyy}(0,y,t)=0,$ the additional boundary terms in \eqref{temp3_0005} and \eqref{temp3_47} vanish. We thus obtain the following energy estimate for $v_{yyy}$
    \begin{equation}
        \label{2vyyy_energy2}
        \begin{aligned}
            [b]
            &\norm{v_{yyy}}^2 + \int_{0}^{t} \left( \norm{v_{yyy}}^2+\norm{\Div p_{yyy}}^2 + \norm{p_{yyy}}^2 \right) \d \tau\\
            \le& C+C\varepsilon^{\frac{1}{2}}\int_{0}^{t}\left(\norm{ \nabla^3v}^2+\norm{\nabla^4p}^2\right)\d\tau.
        \end{aligned}
    \end{equation}
    Combining Lemma \ref{elliptic_regularity2}, \eqref{2D3v_energy2}, \eqref{2D2vy_energy2}, \eqref{2Dvyy_energy2} and \eqref{2vyyy_energy2}, and choosing $\varepsilon$ sufficiently small, we obtain \eqref{3energy4}.
\end{proof}

\begin{lemma}\label{3lemma_energy5}
    Under the assumptions of Lemma \ref{a_priori2}, let $T>0$ be arbitrary and suppose that $(v,p)$ solves the initial-boundary value problem \eqref{reformulated_problem2}, \eqref{reformulated_ib_data2} on $[0,T]$. Then for any $t\in[0,T]$, we have
    \begin{equation}
        \label{3energy5}
        \begin{aligned}
            [b]
            &\norm{v_t}_{H^2}^2 + \norm{p}_{H^4}^2+\norm{p_t}_{H^3}^2  +\int_{0}^{t}\left( \norm{v_t}_{H^2}^2+ \norm{ p_t}_{H^3}^2  \right)\d \tau \le C.
        \end{aligned}
    \end{equation}
\end{lemma}
\begin{proof}
    The lemma follows from Lemma \ref{elliptic_regularity2},  \eqref{3energy1}, \eqref{3energy2}, \eqref{3energy3}, \eqref{3energy4} and \eqref{temp3_52}.
\end{proof}

Combining Lemmas \ref{3lemma_energy1}, \ref{3lemma_energy2}, \ref{3lemma_energy3}, \ref{3lemma_energy4} and \ref{3lemma_energy5} proves Lemma \ref{a_priori2} for the second type of boundary conditions. The large-time behavior for both initial-boundary value problems follows by the same  argument in Section \ref{behavior}.

\vspace{6mm}
\noindent {\bf Acknowledgments:} The first author was supported by Research Centre for Nonlinear Analysis at The Hong Kong Polytechnic University, The Hong Kong Polytechnic University RFS2122-1S05. The second author was supported by the National Natural Science Foundation of China (No. 12571233). The third author was supported by the Basic and Applied Basic Research Foundation of Guangdong Province (No. 2026A1515012081).

\vspace{6mm}

\noindent {\bf Data Availability:} No datasets were generated or analyzed for this study.

\noindent {\bf Conflicts of Interest:} The authors declare that they have no conflicts of interest.

\end{document}